\documentclass[11pt]{article}
\usepackage[margin=1in]{geometry}
\usepackage[T1]{fontenc}
\usepackage[utf8]{inputenc}
\usepackage{hyperref}
\hypersetup{
    colorlinks,
    linkcolor={red!50!black},
    citecolor={blue!50!black},
    urlcolor={blue!80!black}
}
\usepackage{amsmath,amsthm,amssymb,amstext}
\usepackage{mathtools}
\usepackage[basic]{complexity}
\usepackage{multirow}
\usepackage[all,defaultlines=3]{nowidow}
\newcommand{\nof}{\nexists f}
\usepackage{diagbox}

\usepackage[nameinlink,capitalize]{cleveref}
\RemoveFromHook{label}[firstaid/cleveref]

\makeatletter\if@cref@capitalise
\crefname{ex}{Ex.}{Ex.}
\else
\crefname{ex}{ex.}{ex.}
\fi
\Crefname{ex}{Ex.}{Ex.}
\makeatother

\usepackage{config}

\usepackage{enumitem}
\usepackage{graphicx}
\usepackage{float}
\usepackage{tikz}
\usetikzlibrary{decorations}
\usetikzlibrary{decorations.pathreplacing}
\usetikzlibrary{decorations.pathmorphing}
\usetikzlibrary{shapes.geometric}
\usetikzlibrary{calc}
\usetikzlibrary{positioning}
\usepackage{pgf,calc,pgffor,xkeyval}
\usepackage[size=footnotesize]{todonotes}
\usepackage{stackengine}

\usepackage[%
    backend=biber,%
    style=ieee,%
    style=ext-numeric,
    sortcites,%
    citestyle=numeric,%
    sorting=anyt,%
    giveninits=true,%
    url=false,%
    doi=true,
    isbn=false,%
    eprint=false,%
    mincitenames=1,%
    maxcitenames=4,%
    minbibnames=1,%
    maxbibnames=99,%
]{biblatex}

\DeclarePairedDelimiter\ceil{\lceil}{\rceil}

\usepackage{tabularx}

\newcolumntype{Y}{>{\centering\arraybackslash}X}

\colorlet{darkred}{red!80!black}
\colorlet{darkblue}{blue!80!black}
\colorlet{darkgreen}{green!60!black}
\usepackage[size=footnotesize]{todonotes}

\usepackage[size=footnotesize,
            ]{todonotes}
\usepackage{mathtools}
\usepackage[basic]{complexity}
\newcommand{\dist}{\textsf{dist}}
\usepackage{multirow}

\usepackage{authblk}
\usepackage{xcolor,microtype}
\usepackage[shortcuts]{extdash} %

\newcommand{\DVC}[1][k]{\textsc{Distance\=/\texorpdfstring{$#1$}{#1} Vertex Cover}}
\newcommand{\DEC}[1][k]{\textsc{Distance\=/\texorpdfstring{$#1$}{#1} Edge Cover}}
\newcommand{\DVDS}[1][k]{\textsc{Distance\=/\texorpdfstring{$#1$}{#1} Dominating Set}}
\newcommand{\DDS}[1][k]{\textsc{Distance\=/\texorpdfstring{$#1$}{#1} Dominating Set}}
\newcommand{\DEDS}[1][k]{\textsc{Distance\=/\texorpdfstring{$#1$}{#1} Edge Dominating Set}}

\newcommand{\dej}[1][k]{distance\=/\texorpdfstring{$#1$}{#1} $P_j$-dominating edge set}
\newcommand{\dvj}[1][k]{distance\=/\texorpdfstring{$#1$}{#1} $P_j$-dominating vertex set}
\newcommand{\dvc}[1][k]{distance\=/\texorpdfstring{$#1$}{#1} vertex cover}
\newcommand{\dec}[1][k]{distance\=/\texorpdfstring{$#1$}{#1} edge cover}
\newcommand{\dvds}[1][k]{distance\=/\texorpdfstring{$#1$}{#1} dominating set}
\newcommand{\dds}[1][k]{distance\=/\texorpdfstring{$#1$}{#1} dominating set}
\newcommand{\deds}[1][k]{distance\=/\texorpdfstring{$#1$}{#1} edge dominating set}
 
\newcommand{\email}[1]{\href{mailto:#1}{\texttt{#1}}}
\newcommand\extrafootertext[1]{%
    \bgroup
    \renewcommand\thefootnote{\fnsymbol{footnote}}%
    \renewcommand\thempfootnote{\fnsymbol{mpfootnote}}%
    \footnotetext[0]{#1}%
    \egroup
}

\title{Covering and domination at distance in \texorpdfstring{$H$}{H}-free graphs\thanks{Parts of this work appeared in an extended abstract published at the 32nd International Workshop on Combinatorial Algorithms (IWOCA 2021); see \cite{DBLP:conf/iwoca/DallardKM21}.}}

\author[1]{Clément Dallard}
\author[2]{Mirza Krbezlija}
\author[3]{Martin Milanič}

\affil[1]{Department of Informatics, University of Fribourg, Switzerland}
\affil[2]{FAMNIT, University of Primorska, Koper, Slovenia}
\affil[3]{FAMNIT and IAM, University of Primorska, Koper, Slovenia}

\date{}

\begin{document}

\maketitle%
\extrafootertext{Emails: \email{clement.dallard@unifr.ch}, \email{krbezlija.mirza.research@gmail.com}, \email{martin.milanic@upr.si}}
\begin{abstract}
We consider the distance-based variants of four covering and domination problems: Vertex Cover, Dominating Set, Edge Cover, and Edge Dominating Set.
For each positive integer $k$ and each of the four problems, we provide a complete dichotomy of the distance-$k$ variant of the problem on $H$-free graphs, regarding whether the problem is polynomial-time solvable or \NP-complete.
As part of our approach, we investigate, for each $k$, the relationships between the four distance-$k$ covering and domination graph invariants and determine all possible pairs of invariants such that one is bounded by a function of the other.
Whenever this is the case, we provide sharp bounds.

\end{abstract}

\section{Introduction}

\subsection{Background}

Various theoretical and practical motivations have led to generalizations of many classical graph optimization problems to their distance-based variants.
Informally, this means that the adjacency property used to define a feasible solution to a problem is replaced with a relaxed property based on distances in the graph.

For a concrete example, consider the dominating set problem.
A \emph{dominating set} in a graph $G$ is a set $D$ of vertices such that every vertex not in the set has a neighbor in the set, or, equivalently, that every vertex is within distance one from the set $D$.
For a nonnegative integer $k$, a \emph{\dvds} in a graph $G$ is a set $D$ of vertices such that every vertex is at distance at most~$k$ from a vertex in $D$. 
Note that the only distance\=/$0$ dominating set  is the entire vertex set, and a distance\=/$1$ dominating set is the same thing as a dominating set.
The corresponding decision problem is the following.

\problemdef{\DVDS}{A graph $G$ and an integer~$\ell$.}{Does $G$ have a {\dvds} with size at most~$\ell$?}
The \textsc{Dominating Set} problem corresponds to the {\DVDS[1]} problem.
Distance domination was introduced in 1975 by \citeauthor{MR0401519}~\cite{MR0401519} and studied in a more general context in 1976 by \citeauthor{MR449602}~\cite{MR449602}, motivated by applications in communication networks.
\Citeauthor{MR752039} showed that for every $k\ge 1$, the \textsc{Distance\=/$k$ Dominating Set} problem is \NP-complete~\cite{MR752039}.

Similarly, many other classical graph optimization problems can be naturally generalized to their distance variants.
In this paper, we consider three further problems of this type. 
Together with {\DVDS}, all these problems have the common feature that a solution to the problem corresponds to a vertex or an edge subset of the graph such that either every vertex or every edge is at bounded distance from the set.
These concepts, along with the corresponding optimization problems---which we present in their decision variants---are formally defined as follows.
\medskip

For a nonnegative integer $k$, a \emph{\dvc} in a graph $G$ is a set $C$ of vertices such that every edge has an endpoint that is at distance at most~$k$ from a vertex in $C$. 
The corresponding decision problem is the following.
\problemdef{\DVC}{A graph $G$ and an integer~$\ell$.}{Does $G$ have a {\dvc} with size at most~$\ell$?}
Motivated by network-monitoring applications, \citeauthor{sasaki2008security}~\cite{sasaki2008security} studied the distance-based formulation under the name \textsc{Beacon Placement Problem}.
They showed that the problem is \NP-complete for all $k\ge 2$.
Related beacon-placement models involving routing policies were studied by \citeauthor{DBLP:conf/imc/HortonL03}~\cite{DBLP:conf/imc/HortonL03}.
For $k=1$, the problem is also known as \textsc{Vertex-Edge Domination} and is \NP-complete even for bipartite and chordal graphs~\cite{mcrae1994generalizing}. 
Our terminology, \DVC[k], follows the work of \citeauthor{MR2783522}~\cite{MR2783522} from \citeyear{MR2783522}.
Note that a distance-$0$ vertex cover is the same thing as a vertex cover, that is, a set of vertices intersecting all edges.
Furthermore, the {\DVC[0]} problem is referred to as the \textsc{Vertex Cover} problem.

\medskip
For a nonnegative integer $k$, a \emph{\dec} in a graph $G$ is a set $F$ of edges such that every vertex is at distance at most~$k$ from an endpoint of an edge in $F$. 
The corresponding decision problem is defined as follows.

\problemdef{\DEC}{A graph $G$ and an integer~$\ell$.}{Does $G$ have a {\dec} with size at most~$\ell$?}
Note that for any $k\ge 0$, a graph $G$ has a {\dec} if and only if $G$ does not have any isolated vertices.
A {\dec[0]} is the same thing as an edge cover, that is, a set of edges such that every vertex is an endpoint of an edge in the set.
The {\DEC[0]} problem, also called the \textsc{Edge Cover} problem, is solvable in polynomial time for all graphs by matching techniques (see, e.g.,~\cite{west2001introduction}).
The case $k=1$ of the \DEC{} corresponds to the established notion of \emph{edge-vertex domination}; see, for example, \cite{MR2634919,reviewLamprou2021}. 
\NP-completeness for this case was established in \citeyear{MR2634919} by \citeauthor{MR2634919}~\cite[Theorem 4.17]{MR2634919}. 

\medskip
Finally, for a nonnegative integer $k$, a \emph{\deds} in a graph $G$ is a set $F$ of edges such that every edge has an endpoint that is at distance at most~$k$ from an endpoint of an edge in $F$. 
The corresponding decision problem is defined as follows.

\problemdef{\DEDS}{A graph $G$ and an integer~$\ell$.}{Does $G$ have a {\deds} with size at most~$\ell$?}

Although this problem corresponds to {\DVDS[(k+1)]} in the class of line graphs (see \cref{claim-distance in linegraph}), we are not aware of any works studying the problem on its own, except for the case $k = 0$, which corresponds to the \NP-complete \textsc{Edge Dominating Set} problem~\cite{MR579424}.
In fact, a {\deds[0]} is the same thing as an edge dominating set, that is, a set of edges such that every edge not in the set is adjacent to an edge in the set.

\medskip
Given a graph $G$ and an integer $k\ge 0$, the \emph{distance-$k$ domination number} of $G$, denoted by $\gamma_k(G)$, is the minimum size of a {\dvds} in $G$; the \emph{distance-$k$ vertex cover number} of $G$, denoted by $\tau_k(G)$, is the minimum size of a {\dvc} in $G$; the \emph{distance-$k$ edge cover number} of $G$, denoted by $\rho_k(G)$, is the minimum size of a {\dec} in $G$ (or $\infty$ if such a set does not exist); and, finally, the \emph{distance-$k$ edge domination number} of $G$, denoted by $\gamma_k'(G)$, is the minimum size of a {\deds} in $G$.
While we keep the terms ``{\dvc}'' and ``\dec'' in line with the already established terminology  ``vertex cover'' and ``edge cover,'' we sometimes use the terms ``dominating'' and ``dominated'' instead of ``covering'' and ``covered.''
The four distance covering and domination problems and the corresponding invariants are summarized in \cref{table:the-four-problems}.

\begin{table}[!h]
\def\arraystretch{1.25}
\centering\begin{tabular}{|c|cc|cc|}
  \hline
    \diagbox[width=40mm,height=16mm]{are\\dominated}{dominating\\ with} 
  & \multicolumn{2}{c|}{vertices} &  \multicolumn{2}{c|}{edges} \\ 
  \hline
  \multirow{2}{*}{vertices}  & \textsc{Distance\=/$k$} &  \multirow{2}{*}{$\gamma_k(G)$} &  \textsc{Distance\=/$k$}& \multirow{2}{*}{$\rho_k(G)$}\\[-5pt]
  & \textsc{Dominating Set} & &  \textsc{Edge Cover} &\\
  \hline
  \multirow{2}{*}{edges}  & \textsc{Distance\=/$k$} & \multirow{2}{*}{$\tau_k(G)$} & \textsc{Distance\=/$k$} & \multirow{2}{*}{$\gamma'_k(G)$}\\[-5pt]
  &  \textsc{Vertex Cover} & & \textsc{Edge Dominating Set} &\\
  \hline
\end{tabular}
\caption{The four distance covering and domination problems and invariants on graphs. Each row indicates the type of objects (either vertices or edges) that need to be dominated to within distance~$k$. Similarly, each column indicates the types of objects that are selected in the corresponding set in order to dominate at distance the objects specified in each of the rows.}\label{table:the-four-problems}
\end{table}

\subsection{Motivation and results}

Typically, an \NP-complete graph problem remains intractable even under significant structural restrictions on the input instances (see, e.g., \cref{related-work}).
It is thus an interesting question to determine the boundary between easy and hard cases, that is, to identify the most general conditions on input instances that still guarantee polynomial-time solvability and the most restrictive conditions under which the problem remains \NP-complete.
A popular and often fruitful approach in this regard is to study hereditary graph classes, that is, graph classes defined by excluding a fixed family of graphs as induced subgraphs.

In the present work, we focus on the complexity of the distance-based variants of \textsc{Edge Cover}, \textsc{Dominating Set}, \textsc{Edge Dominating Set}, and \textsc{Vertex Cover} problems on classes defined by one forbidden induced subgraph.
Our main result is a complete complexity dichotomy, for each fixed positive integer $k$, for the four considered distance problems in the class of graphs excluding a fixed graph $H$ as an induced subgraph.
We denote the $t$-vertex path by~$P_t$, the disjoint union of two graphs~$H_1$ and~$H_2$ by~${H_1+H_2}$, and the disjoint union of~$t$ copies of a graph~$H$ by~$tH$.

\vbox{
\begin{theorem}\label{full-dichotomy}
For every graph $H$ and every integer $k\ge 1$, the following holds:
\begin{enumerate}
    \item \textsc{Distance\=/$k$ Dominating Set} and \textsc{Distance\=/$k$ Edge Cover} are solvable in polynomial time in the class of $H$-free graphs if $H$ is an induced subgraph of $P_{2k+2}+sP_k$, for some $s\ge 0$, and \NP-complete otherwise.
    \item \textsc{Distance\=/$k$ Vertex Cover} and \textsc{Distance\=/$k$ Edge Dominating Set} are solvable in polynomial time in the class of $H$-free graphs if $H$ is an induced subgraph of $P_{2k+2}+sP_{\max\{k,2\}}$, for some $s\ge 0$, and \NP-complete otherwise.
\end{enumerate}
\end{theorem}
}

These results contrast with the corresponding results for the basic variants of the problems.
Recall that the \textsc{Edge Cover} problem is polynomial-time solvable on general graphs but the \DEC[k] problem is \NP-complete for all $k \geq 1$.
For the case $k = 1$ of \textsc{Distance\=/$k$ Dominating Set}, that is, for the \textsc{Dominating Set} problem,
\citeauthor{korobitsin1992complexity}~\cite{korobitsin1992complexity} proved that the problem is \NP-complete on $H$-free graphs unless $H$ is an induced subgraph of some $P_4+sP_1$, in which case the problem is polynomial-time solvable.
\cref{full-dichotomy} significantly generalizes \citeauthor{korobitsin1992complexity}'s result.
For \textsc{Vertex Cover} and \textsc{Edge Dominating Set}, the complexity status of the problem in the class of $H$-free graphs is largely incomplete.
For~\textsc{Vertex Cover}, it is open even for the case when $H$ is a path (see~\Cref{related-work} for details), while \textsc{Edge Dominating Set} was recently shown to be \NP-complete in the class of $P_8$-free graphs (see~\cite{hanaka2026edgedominatingsetnpcomplete}).
To the best of our knowledge, our results also provide the first \NP-completeness proofs for \textsc{Distance\=/$k$ Edge Cover} for all $k\ge 2$ as well as for \textsc{Distance\=/$k$ Edge Dominating Set} for all $k\ge 1$.

As part of our approach, we also investigate the relationships between the four covering and domination graph invariants at distance $k$, for each fixed nonnegative integer $k$ (see \cref{lemma bounds}).
In all cases, we either show that the obtained bound is sharp or that no bound exists.

\subsection{Related work}\label{related-work}

To the best of our knowledge, the first systematic study aimed towards developing a complexity dichotomy for distance-based generalizations of some classical graph optimization problem was done in \citeyear{MR3910075} by \citeauthor{MR3910075}~\cite{MR3910075}.
They considered a natural distance generalization of the notion of independent set: given a positive integer $k$, a set $S$ of vertices in a graph $G$ is a \emph{distance\=/$k$ independent set} (also known as a \emph{$k$\=/scattered set}) if any two distinct vertices in $S$ are at distance at least~$k$ from each other.
\Citeauthor{MR3910075} studied subexponential-time algorithms for finding distance-$k$ independent sets of maximum size in $H$-free graphs.

\medskip
Various aspects of distance domination are surveyed by \citeauthor{MR4180631}~\cite{MR4180631,MR1605697}.
For any fixed $k\ge 1$, the \textsc{Distance\=/$k$ Dominating Set} problem is \NP-complete even for bipartite graphs and for chordal graphs (see~\cite{MR752039}).
On the other hand, the problem is polynomial-time solvable for permutation graphs (see~\cite{MR3511857}), strongly chordal graphs (see~\cite{chang1988labeling}), dually chordal graphs (which generalize strongly chordal graphs, see~\cite{brandstadt1998algorithmic}), AT-free graphs (see~\cite{chang2003powers}), and graphs of bounded mim-width if a decomposition tree is given (see~\cite{MR4020556}).
The special case when $k=1$, that is, the \textsc{Dominating Set} problem, is known to be \NP-complete on split graphs (see~\cite{bertossi1984dominating} and~\cite{corneil1984clustering}), undirected path graphs (see~\cite{booth1982dominating}), as well as on planar graphs of maximum degree~3 (see~\cite{gareyjohnson}) and unit disk graphs (see~\cite{clark1990unit}).
For all $k\ge 1$, the parameterization of the \textsc{Distance\=/$k$ Dominating Set} problem by solution size is \textsf{W}[2]-hard (see~\cite{MR1342997,jiang2012parameterized,lokshtanov2013hardness}) but fixed-parameter tractable in powers of nowhere dense graph classes and map graphs~\cite{MR3927742}.
Distance-$k$ dominating sets were also studied in the context of their relation with distance-$k$ independent sets, in various graph classes including trees (see~\cite{MR0401519}), strongly chordal graphs (see~\cite{MR752039}), sparse graph classes (see~\cite{MR3948126}), and nowhere dense graph classes (see~\cite{MR4207281}).
\medskip

The case $k = 0$ of the \DVC[k] problem, corresponding to the \textsc{Vertex Cover} problem, is equivalent to the \textsc{Independent Set} problem\footnote{The two problems are equivalent in the sense that one problem is \NP-complete in some graph class if and only if the other problem is \NP-complete as well. This follows from the well-known observation that the number of vertices of a graph equals the sum of its independence number and its vertex-cover number.} and has been the subject of great interest in algorithmic graph theory.
One of the key questions in this area, investigated for decades, is whether for every positive integer $p$, the vertex cover problem can be solved in polynomial time in the class of graphs not containing a $p$-vertex path as an induced subgraph.
While the solution for $p = 4$ has been known at least since 1981~\cite{MR619603}, the cases of $p = 5$ and $p = 6$ were settled only in 2014 and in 2019, respectively, by~\citeauthor{MR3376403}~\cite{MR3376403} and~\citeauthor{MR4374260}~\cite{MR4374260}.
The case with $p\ge 7$ is only known to be solvable in quasi-polynomial time~\cite{DBLP:conf/focs/GartlandL20,DBLP:conf/sosa/PilipczukPR21}.
For $P_7$-free graphs of bounded clique number, %
\Citeauthor{reviewChudnovsky2025}~\cite{reviewChudnovsky2025} obtained a polynomial-time algorithm for Maximum Weight Independent Set and more general sparse induced subgraph problems. 
Going beyond forbidden induced paths, the following more general question is open: 
``Is the \textsc{Vertex Cover} problem polynomial-time solvable in the class of $H$-free graphs whenever every component of $H$ is either a path or a subdivision of the claw?''
While this restriction on $H$ is necessary for the polynomial-time solvability (unless $\P = \NP$; see~\cite{MR765704}) and sufficient for quasi-polynomial-time solvability (see \Citeauthor{reviewGartland2024}~\cite{reviewGartland2024}), 
it is not known whether it is sufficient for polynomial-time solvability.
In this regard, sufficiency was shown for some specific graphs $H$ (see, e.g.,~\cite{MR2046653,MR3763297}), for graphs of bounded maximum degree~\cite{MR4415098} and, more generally, for classes excluding a fixed complete bipartite graph as a subgraph (see~\cite{reviewAbrishami2026}).
Further known results regarding the complexity of the \textsc{Vertex Cover} problem in specific graph classes include \NP-completeness on cubic planar graphs (see~\cite{mohar2001face}) and dually chordal graphs (see~\cite{MR2783522}) and polynomial-time solvability for perfect graphs (see~\cite{grotschel2012geometric}) and their subclasses (see~\cite{MR2063679}), AT-free graphs (see~\cite{broersma1999independent}), and graphs of bounded clique-width (which follows from the results in~\cite{courcelle2000linear,oum2008approximating}).
From the parameterized complexity standpoint, the natural parameterization of \textsc{Vertex Cover} is fixed-parameter tractable (see~\cite{downey2012parameterized}).

Distance-$1$ vertex covers are also called \emph{vertex-edge dominating sets} (see, for example, \cite{MR830720,MR4622717,MR3984324}).
The \textsc{Distance\=/$k$ Vertex Cover} problem is known to be \NP-complete on general graphs for $k=1$ (see~\cite{mcrae1994generalizing}), as well as for all $k\ge 2$ (see~\cite{sasaki2008security}).
In the case when $k=1$, that is, for the \textsc{Distance-1 Vertex Cover} problem, the problem is \NP-complete for bipartite and chordal graphs (see~\cite{mcrae1994generalizing}), undirected path graphs (see~\cite{paul2019vertex}), subcubic bipartite planar and cubic planar graphs (see~\cite{ziemann2020vertex}), and unit disk graphs (see~\cite{jena2021vertex}).
Regarding polynomial-time solvability, it is interesting to notice that, in contrast to the case $k = 0$, whenever $k\ge 1$ the \textsc{Distance\=/$k$ Vertex Cover} problem is polynomial-time solvable on dually chordal graphs, which include strongly chordal graphs and interval graphs (see~\cite{MR2783522}).
Let us also note that unless $\P = \NP$, the polynomial-time solvability of \textsc{Distance\=/$k$ Vertex Cover} for strongly chordal graphs, for $k\ge 1$, cannot be generalized to the class of perfect graphs and, in fact, not even to the class of chordal graphs, for which the \NP-completeness of the problem is proved in this paper (see \cref{NP-complete DVC 2Pk+1 chordal}).
We remark that the notion of vertex cover has also been generalized with respect to the length of paths that need to be intersected: a \emph{$k$-path vertex cover} is a set of vertices intersecting every path of order $k$ (see \cite{MR2806015,MR3056999,MR3526671,MR3583562}).
An equivalent notion, known as \emph{$k$-path transversal}, is defined as a set of vertices whose removal leaves a graph that does not contain a path of order $k$~\cite{MR3987192}.
The framework of Ahn, Kim, and Kwon~\cite{MR5030411} unifies the two families of vertex-selection problems considered here: setting $p=1$, $r=k$, and $\mathcal F=\{P_1\}$ or $\{P_2\}$ yields \DDS[k] or \DVC[k], respectively. 
For fixed $k$, it gives almost linear kernels on nowhere dense classes and linear kernels on classes of bounded expansion, parameterized by the solution size.
\medskip

In the case of the \textsc{Edge Dominating Set} problem, much more is known about the basic variant of the problem than about its distance-based generalizations.
The problem is \NP-complete on subcubic bipartite graphs and subcubic planar graphs (see~\cite{MR579424}), as well as on planar bipartite graphs, planar cubic graphs, line graphs of planar bipartite graphs (see~\cite{horton1993minimum}), and strongly chordal graphs  (see~\cite{hanaka2026edgedominatingsetnpcomplete}).
From the parameterized complexity standpoint, the natural parameterization of the \textsc{Edge Dominating Set} problem is fixed-parameter tractable (see~\cite{fernau2006edge}).
Polynomial-time algorithms are known for bipartite permutation graphs (see~\cite{srinivasan1995edge}), graphs of bounded clique-width (see~\cite{espelage2001solve}, \cite{kobler2003edge}, and~\cite{oum2008approximating}), 
complements of chordal graphs (which generalize the class of split graphs, see~\cite{srinivasan1995edge}), and, more generally, $sP_2$-free graphs, for any positive integer $s$.
This latter result follows from the fact that each $sP_2$-free graph has at most polynomially many maximal independent sets (see~\cite{alekseev1991number} or \cite{balas1989graphs}) and the fact that the \textsc{Edge Dominating Set} problem is solvable in polynomial time in any class of graphs with at most polynomially many maximal independent sets, which follows from a result of \citeauthor{srinivasan1995edge}~\cite{srinivasan1995edge} and the fact that in a graph with polynomially many maximal independent sets, all maximal independent sets can be computed in polynomial time (see~\cite{tsukiyama1977new,MR2159537,MR4083179}).
For all $k\ge 1$, the \textsc{Distance\=/$k$ Edge Dominating Set} problem is polynomial-time solvable for graphs of bounded treewidth (using the results of~\cite{arnborg1991easy,bodlaender1996linear}).
\medskip

Recall that the \textsc{Edge Cover} problem is known to be polynomial-time solvable for general graphs.
For $k=1$, the \textsc{Distance\=/$k$ Edge Cover} problem is also known as \textsc{Edge-Vertex Domination}; 
\citeauthor{lewis2007vertex}~\cite{lewis2007vertex} proved that the problem is \NP-complete even for bipartite graphs. 
Subsequent related work includes budgeted and partial edge-vertex domination~\cite{reviewLamprou2021}; Singireddy and Basappa~\cite{reviewSingireddy2025} give a polynomial-time approximation scheme for edge-vertex domination on unit disk graphs.
It follows from~\cite{arnborg1991easy} and~\cite{bodlaender1996linear} that
for all $k\ge 1$ the \textsc{Distance\=/$k$ Edge Cover} problem is polynomial-time solvable on graphs of bounded treewidth.
\medskip

Distance-based generalizations of several other graph concepts were studied in the literature, including matchings~\cite{MR678027,MR2783522},  cliques~\cite{MR35975,mokken1979cliques}, and independent sets~\cite{MR4407501,MR3149106,MR752039,MR3593955,MR3948126,MR4207281,MR3854781,MR3910075}.

\subsection{Structure of the paper}

In \cref{sec:prelim}, we summarize the necessary graph theory definitions.
In \cref{sec:bounds}, we study the relationships between the graph invariants at distance $k$ considered in this paper, for each fixed nonnegative integer $k$.
In \cref{sec:NP-completeness}, we derive \NP-completeness results for all four studied problems, for each $k \geq 1$, on graph classes that exclude a fixed graph $H$ as an induced subgraph.
These results are obtained in two steps: first we show that, for $k \geq 1$, all four problems are \NP-complete if $H$ is not a linear forest, that is, not every component of $H$ is a path (see \cref{subsec:claw,subsec:cycle}); then we look at the cases when $H$ is a linear forest and provide further \NP-completeness results in those restricted graph classes.
We complement these results by polynomial-time algorithms when $H$ belongs to certain families of linear forests, as discussed in \cref{sec:poly}.
Put together, \cref{sec:NP-completeness,sec:poly} provide a complete complexity dichotomy of each problem in the case of $H$-free graphs, as we show in \cref{sec:dichotomies}.

\section{Preliminaries}\label{sec:prelim}

All graphs in this paper are finite, simple, and undirected.
Let $G$ be a graph. 
The \emph{order} of $G$ is the number of vertices in it.
We denote by $V(G)$ the vertex set of $G$ and by $E(G)$ its edge set.
For a vertex $v\in V(G)$, we denote by $N_G(v)$ (or simply $N(v)$ if the graph is clear from the context) the set of neighbors of $v$ in $G$,
by $N_G[v]$ (or simply $N[v]$) the set $N_G(v)\cup \{v\}$. The \emph{degree} of a vertex $v$ is the cardinality of $N(v)$.
An \emph{isolated vertex} in a graph $G$ is a vertex with degree $0$, and an \emph{isolated edge} is an edge both endpoints of which have degree $1$.
For a positive integer $n$, we denote by $P_n$, $C_n$, and $K_n$ the path graph, the cycle graph, and the complete graph of order $n$, respectively.
An \emph{internal vertex} in a path $P_n$ is a vertex of degree two; the vertices of a path that are not internal are its \emph{endpoints} (note that $P_1$ has only one endpoint).
The \emph{length} of a path or a cycle is the number of edges in it.
The \emph{girth} of a graph $G$ is the minimum length of a cycle in $G$ (or $\infty$ if $G$ is acyclic).
A \emph{clique} in a graph $G$ is a set of pairwise adjacent vertices, and an \emph{independent set} is a set of pairwise non-adjacent vertices.
A graph $G$ is \emph{bipartite} if it has a \emph{bipartition}, that is, a partition of its vertex set into two independent sets.
For nonnegative integers $m$ and $n$, we denote by $K_{m,n}$ the complete bipartite graph with a bipartition $\{X,Y\}$ such that $|X| = m$, $|Y| = n$, and every vertex in $X$ is adjacent to every vertex in $Y$.
The \emph{claw} is the graph $K_{1,3}$.
Given two graphs $G$ and $H$, we denote by $G+H$ their disjoint union.
For a nonnegative integer $s$, we denote by $sG$ the disjoint union of $s$ copies of $G$.

Given two vertices $u,v$ in a graph $G$, a \emph{$u,v$-path in $G$} is a subgraph of $G$ isomorphic to a path with endpoints $u$ and $v$.
The \emph{distance} between two vertices $u$ and $v$ in $G$ is denoted by $\dist_G(u,v)$ and defined as the length of a shortest path between $u$ and $v$ (or $\infty$ if there is no $u,v$-path in $G$).
Given two sets $A, B \subseteq V(G)$, we denote by $\dist_G(A,B)$ the minimum over all distances in $G$ between a vertex in $A$ and a vertex in $B$.
When clear from context, we may simply write $\dist(A,B)$.
For simplicity, if $A$ contains a unique element $a$, then we may simply write $\dist(a,B)$, and similarly for $B$.
This notion is naturally extended to the case when $A$ or $B$ is an edge set. We set $\dist_G(A,B)=\infty$ if either set is empty.

An \emph{induced subgraph} of a graph $G$ is any graph $H$ such that $V(H)\subseteq V(G)$ and $E(H) = \{\{u,v\}\in E(G) : u,v\in V(H)\}$.
Given a graph $G$ and a set $S\subseteq V(G)$, we denote by $G[S]$ the \emph{subgraph of $G$ induced by $S$}, that is, the unique induced subgraph of $G$ with vertex set $S$.
Given two graphs $G$ and $H$, we say that $G$ is \emph{$H$-free} if no induced subgraph of $G$ is isomorphic to $H$.
More generally, for graphs $H_1,\ldots, H_p$, we say that $G$ is $\{H_1,\ldots, H_p\}$-free if $G$ is $H_i$-free for all $i\in \{1,\ldots, p\}$.

The connected components of a graph are sometimes referred to as its \emph{components}.
A \emph{matching} in a graph $G$ is a set of pairwise disjoint edges.
A matching in $G$ is \emph{maximal} if it is not contained in any larger matching, \emph{perfect} if every vertex in $G$ is incident with an edge in the matching, and \emph{induced}  if $G$ contains no edge whose endpoints belong to different edges of the matching.
The \emph{line graph} of a graph $G$ is the graph, denoted by $L(G)$, with vertex set $E(G)$ in which two distinct vertices are adjacent if and only if the corresponding edges of $G$ have an endpoint in common. 
It is well known, and easily observed, that line graphs are claw-free.
A graph is \emph{chordal} if it does not contain an induced cycle of length at least four, \emph{planar} if it can be drawn on the plane with no edge crossings, and \emph{cubic} if every vertex has degree three. 
A \emph{linear forest} is a disjoint union of paths.
The operation of \emph{subdividing} an edge $\{u,v\}$ in a graph $G$ means deleting the edge and introducing a new vertex $w$ adjacent precisely to $u$ and $v$.
For graph-theoretic terms not defined here, we refer to~\cite{west2001introduction}.

For a graph $G$, a \emph{minimum \dvds} in $G$ is a {\dvds} with minimum size. 
Minimum {\dvc}s, {\dec}s, and {\deds}s are defined analogously.

For the sake of completeness, we recall the definitions of four classical vertex and edge domination and covering concepts.
Given a graph $G= (V,E)$, a \emph{dominating set} in $G$ is a set of vertices such that every vertex not in the set has a neighbor in the set.
A \emph{vertex cover} in $G$ is a set of vertices such that every edge in $G$ has at least one endpoint in the set.
Given a graph $G$, we denote by $\tau(G)$ the \emph{vertex cover number} of $G$, that is, the minimum size of a vertex cover in $G$.
Note that $\tau(G) = \tau_0(G)$.
An \emph{edge cover} in $G$ is a set of edges such that every vertex in $G$ is incident with an edge from the set.
An \emph{edge dominating set} in $G$ is a set of edges such that every edge in $G$ not in the set shares an endpoint with an edge in the set.
Given a graph $G$, we denote by $\gamma'(G)$ the \emph{edge domination number} of $G$, that is, the minimum size of an edge dominating set in $G$.
Note that $\gamma'(G) = \gamma'_0(G)$.

The set of nonnegative integers is denoted by $\mathbb{Z}_+$.

\section{Bounds}\label{sec:bounds}
In this section, we investigate the relationships between the four distance covering and domination graph invariants, for each fixed nonnegative integer $k$. 
More precisely, for each $k$ we determine all possible pairs of invariants $\mu,\sigma\in\{\gamma_k,\tau_k,\rho_k,\gamma'_k\}$ such that the value of $\mu(G)$ is bounded from above by some function of $\sigma(G)$ for all graphs $G$ for which the two invariants are well-defined.

Interestingly, the classification is independent of $k$. 
For each fixed $k$, neither of the two invariants in which \textsl{vertices} are dominated at distance can be bounded from above by any of the two invariants in which \textsl{edges} are dominated at distance. 
On the other hand, for all the other invariant pairs, we obtain a sharp inequality bounding one invariant in terms of the other.
We use the obtained inequalities, which for positive $k$ are also independent of the value of $k$, in \cref{sec:poly}, when deriving polynomial-time algorithms for the four distance problems in special graph classes.

For later use, we state the following straightforward relationships between distance-$k$ dominating sets and distance\=/$k$ vertex covers, and between distance-$k$ edge covers and distance\=/$k$ edge dominating sets.

\begin{observation}\label{observation}
For every graph $G$ and every integer $k\ge 0$, the following holds.
\begin{enumerate}[label=(\alph*)] 
\item Every distance-$k$ dominating set in $G$ is also a distance\=/$k$ vertex cover.\label{dvds is also dvc}
\item Every distance-$k$ edge cover in $G$ is also a distance\=/$k$ edge dominating set.
\label{dec is also deds}
\end{enumerate}
\end{observation}

We first prove a useful lemma establishing certain inequalities between the considered distance parameters.

\begin{lemma}\label{lemma bounds0}
Let $k\ge 0$ be an integer and $G$ a graph.
Then, the following inequalities hold.
\[\gamma'_k(G)\le \tau_k(G)\le  2\gamma'_k(G)~~~\textrm{and}~~~\tau_k(G)\le \gamma_k(G)\,.\]
Furthermore, if $G$ has no isolated vertices, then 
\[\gamma'_k(G)\le\rho_k(G)\le \gamma_k(G)\le 2\rho_k(G)\,.\]
\end{lemma}

\begin{proof}
First we show that $\gamma'_k(G)\le \tau_k(G)$.
Let $C$ be a minimum distance\=/$k$ vertex cover in~$G$.
Note that every vertex in $C$ is incident with an edge of $G$, by the minimality of $C$.
We construct a set $F\subseteq E(G)$ as follows: for every vertex $u\in C$ we add one edge incident with $u$ to $F$.
Then, for every edge $e\in E(G)$, we have $\dist(e, F)\le \dist(e, C)\le k$, where the first inequality follows by the construction of $F$ and the second one from the fact that $C$ is a distance\=/$k$ vertex cover in~$G$.
Hence, $F$ is a distance\=/$k$ edge dominating set in $G$, implying $\gamma'_k(G)\le |F|\le |C|=\tau_k(G)$, as claimed.

We next show that $\tau_k(G)\le 2\gamma'_k(G)$.
Fix a minimum distance\=/$k$ edge dominating set $F$ in $G$ and let $C$ be the set of vertices $u\in V(G)$ such that $u$ is incident with an edge in $F$.
Note that $|C|\le 2|F|$.
We claim that $C$ is a distance\=/$k$ vertex cover in~$G$.
Let $e\in E(G)$ be arbitrary.
Since $F$ is a distance\=/$k$ edge dominating set in $G$, we have that $\dist(e, F)\le k$, that is, $\dist(e, v)\le k$ for some vertex $v\in V(G)$ incident with an edge in $F$.
Observe that $v\in C$.
Therefore, $\dist(e, C)\le \dist(e, v)\le k$, implying that $C$ is a distance\=/$k$ vertex cover in~$G$.
Thus, $\tau_k(G)\le |C|\le 2|F|=2\gamma'_k(G)$.

To show that $\tau_k(G)\le \gamma_k(G)$, recall from \hyperref[dvds is also dvc]{\cref*{observation}\ref*{dvds is also dvc}} that every distance-$k$ dominating set $D$ in $G$ is also a distance\=/$k$ vertex cover.
Taking $D$ to be a minimum distance-$k$ dominating set in $G$, we thus get $\tau_k(G)\le |D|= \gamma_k(G)$.

From now on, assume that $G$ has no isolated vertices.
The bound $\gamma'_k(G)\le \rho_k(G)$ follows immediately from \hyperref[dec is also deds]{\cref*{observation}\ref*{dec is also deds}}.
Next, we show that $\rho_k(G)\le \gamma_k(G)$.
Let $D$ be a minimum distance\=/$k$ dominating set in~$G$.
We construct a set $F\subseteq E(G)$ in the following way: for every vertex $u\in D$ we add one edge $\{u,v\}\in E(G)$ to $F$.
Note that this is possible since $G$ has no isolated vertices.
We claim that $F$ is a distance\=/$k$ edge cover in~$G$.
Let $u\in V(G)$ be arbitrary.
Since $D$ is a distance\=/$k$ dominating set in $G$, we have $\dist(u, D)\le k$, and, hence, $\dist(u, F)\le \dist(u, D)\le k$.
Therefore, $F$ is a distance\=/$k$ edge cover in~$G$.
Hence, $\rho_k(G)\le |F|\le |D|=\gamma_k(G)$, as claimed.

Finally, we show that $\gamma_k(G)\le 2\rho_k(G)$.
Let $F$ be a minimum distance\=/$k$ edge cover in~$G$.
Define $D$ to be the set of vertices $u\in V(G)$ such that $u$ is incident with an edge in $F$.
Note that $|D|\le 2|F|$.
We claim that $D$ is a distance\=/$k$ dominating set in~$G$.
Let $v\in V(G)$ be arbitrary.
Since $F$ is a distance\=/$k$ edge cover in $G$, we have that $\dist(v, F)\le k$, that is, $\dist(v, u)\le k$ for some vertex $u\in V(G)$ such that $u$ is incident with an edge in $F$.
Observe that $u\in D$.
Therefore, $\dist(v, D)\le \dist(v, u)\le k$, implying that $D$ is a distance\=/$k$ dominating set in~$G$.
Thus, $\gamma_k(G)\le |D|\le 2|F|=2\rho_k(G)$.
\end{proof}

The main result of this section is the following theorem (see also \cref{table-bounds} for a summary of the results).

\begin{theorem}\label{lemma bounds}
Let $k\ge 0$ be an integer.
Then, for every graph $G$ with at least one vertex, the following inequalities hold.
\begin{enumerate}[label=\arabic*)]
    \item\label{item1} $\gamma'_k(G)\le \tau_k(G)$.
    \item\label{item2} $\gamma'_k(G)\le \left\{\begin{array}{ll}
    \gamma_k(G), & \hbox{if $k\ge 1$;}\\
    \gamma_k(G)/2, & \hbox{if $k= 0$.}\\
   \end{array}
    \right.$
    \item\label{item3} $\tau_k(G)\le 2\gamma'_k(G)$.
    \item\label{item4} $\tau_k(G)\le \left\{\begin{array}{ll}
    \gamma_k(G), & \hbox{if $k\ge 1$;}\\
    \gamma_k(G)-1, & \hbox{if $k= 0$.}\\
   \end{array}
    \right.$
\end{enumerate}
Furthermore, if $G$ has no isolated vertices, then the following inequalities hold.
\begin{enumerate}[resume,label=\arabic*)]
    \item\label{item5} $\gamma_k'(G) \leq \rho_k(G)$.
   \item\label{item6} $\tau_k(G)\le \left\{\begin{array}{ll}
    2\rho_k(G), & \hbox{if $k\ge 1$;}\\
    2\rho_k(G)-1, & \hbox{if $k= 0$.}\\
   \end{array}
    \right.$
     \item\label{item7} $\rho_k(G)\le \left\{\begin{array}{ll}
    \gamma_k(G), & \hbox{if $k\ge 1$;}\\
    \gamma_k(G)-1, & \hbox{if $k= 0$.}\\
   \end{array}
    \right.$
    \item\label{item8} $\gamma_k(G) \leq 2\rho_k(G)$.
\end{enumerate}
For each $k\ge 0$, all the above inequalities are sharp, even when restricted to the case of connected graphs and for arbitrarily large values of the corresponding invariants.
On the other hand, for $\mu\in \{\rho_k,\gamma_k\}$ and $\sigma\in \{\gamma'_k,\tau_k\}$, there is no function $f$ such that $\mu(G)\le f(\sigma(G))$ for all graphs $G$.
\end{theorem}

\begin{table}[ht]
\begin{center}
\def\arraystretch{1.75}
\begin{tabularx}{0.85\textwidth}{|Y||Y|Y|Y|Y|}
  \hline
$\mu\le f(\sigma)$ & $\gamma_k'$ & $\tau_k$ & $\rho_k$ & $\gamma_k$ \\
\hline\hline
$\gamma_k'$ & $=$ & $\tau_k$ & $\rho_k$ & $\gamma_k$ {\footnotesize ($\diamondsuit$)}\\
\hline
$\tau_k$ & $2\gamma_k'$ & $=$ & $2\rho_k$ {\footnotesize ($\star$)} & {$\gamma_k$ {\footnotesize ($\star$)}}\\
\hline
$\rho_k$ & $\nof$ & $\nof$ & $=$ & $\gamma_k$ {\footnotesize ($\star$)}\\
\hline
$\gamma_k$ &  $\nof$ & $\nof$ & $2\rho_k$ & $=$\\
\hline
\end{tabularx}
\caption{Sharp upper bounds for the four covering and domination parameters at distance in terms of others. 
The entry in a row indexed by parameter $\mu$ and in a column indexed by parameter $\sigma$ represents either that $\mu$ is not bounded from above by any function of $\sigma$ (in this case the entry is~``$\nof$''), or gives an upper bound for $\mu$ in terms of a function of $\sigma$, for all graphs $G$ such that both $\mu(G)$ and $\sigma(G)$ are defined.
For $k = 0$,  the bound marked by {\footnotesize ($\diamondsuit$)} can be improved to $\gamma_0/2$ and each of the bounds marked by {\footnotesize ($\star$)} can be improved by subtracting one.}
\label{table-bounds}
\end{center}
\end{table}

\begin{proof}
For $k\ge 1$, all the eight inequalities stated in the theorem follow immediately from the chains of inequalities given by \cref{lemma bounds0}.
For $k = 0$, the bound $\gamma_k'(G)\le \gamma_k(G)$ can be improved to the bound $\gamma_0'(G)\le\gamma_0(G)/2$.
First, note that for every graph $G$, the only distance-$0$ dominating set of any graph is the entire vertex set, and, hence, $\gamma_0(G) = |V(G)|$.
As shown by \citeauthor{MR579424}~\cite{MR579424}, every graph $G$ has a minimum edge dominating set $F$ that is a matching, and, hence, $\gamma_0'(G)\le |F|\le |V(G)|/2 = \gamma_0(G)/2$.
The bounds  $\tau_k(G)\le \gamma_k(G)$ and $\tau_k(G)\le 2\rho_k(G)$ can be improved by one in the case $k = 0$, assuming for the latter bound that $G$ has no isolated vertices. 
Indeed, we have $\tau_0(G) \le |V(G)|-1 = \gamma_0(G)-1\le 2\rho_0(G)-1$, where the first inequality follows from the fact that for every vertex $v\in V(G)$, the set $V(G)\setminus\{v\}$ is a vertex cover, and the second one from the inequality $\rho_0(G)\ge |V(G)|/2$, which holds since every edge dominates at distance $0$ exactly two vertices.
Similarly, the bound $\rho_k(G)\le \gamma_k(G)$ for graphs without isolated vertices can be improved in the case $k = 0$ to the bound $\rho_0(G)\le \gamma_0(G)-1$.
One can greedily construct an edge cover $F$ in $G$ with size at most $|V(G)|-1 = \gamma_0(G)-1$ by setting $F = \{e\}$ for an arbitrary edge $e\in E(G)$, and adding to $F$, for each of the $|V(G)|-2$ vertices $u\in V(G)$ that are not endpoints of $e$, an arbitrary edge of $G$ incident with $u$.

Next, we show that for any $k \geq 0$, neither of the two invariants in which vertices are dominated within distance $k$ (that is, $\rho_k$ and $\gamma_k$) can be bounded from above by a function of any of the two invariants in which edges are dominated within distance $k$ (that is, $\gamma'_k$ and $\tau_k$). 
For an integer $n\ge 2$, let $G_n$ be the graph obtained from the star $K_{1,n}$ by subdividing every edge $k$ times.
Let $u$ be the original center of the star and let $v\in N_{G_n}(u)$.
Note that $\{u\}$ is a distance-$k$ vertex cover and that $\{uv\}$ is a distance-$k$ edge dominating set in $G_n$.
Thus, $\tau_k(G_n) = \gamma'_k(G_n) = 1$.
Observe that $G_n$ contains exactly $n$ leaves (that is, vertices of degree~$1$).
Furthermore, at most one leaf is at distance at most $k$ in $G_n$ from any fixed vertex or edge.
Hence, every distance-$k$ edge cover in $G_n$ contains at least $n$ edges and every distance-$k$ dominating set contains at least $n$ vertices.
In particular, for any function $f:\mathbb{Z}_+\to\mathbb{Z}_+$, choose $n=f(1)+2$. 
Then, $n\ge 2$ and for each $\mu\in\{\rho_k,\gamma_k\}$ and $\sigma\in\{\gamma_k',\tau_k\}$, the graph $G_n$ satisfies $\mu(G_n)\ge n>f(1)=f(\sigma(G_n))$.

It remains to construct examples showing that the bounds given by \cref{lemma bounds} are sharp.
We consider eight families of connected graphs, each showing sharpness of some of the bounds.
For bounds involving $\gamma_0$, it is useful to recall that for every graph $G$, the only distance-$0$ dominating set of any graph is the entire vertex set, and, hence, $\gamma_0(G) = |V(G)|$.

\medskip
\noindent\textbf{Sharpness of the bound $\mathbf{\rho_0(G)\le \gamma_0(G)-1}$.}
Consider the family of stars, that is, let $n$ be a positive integer and let $G$ be the graph $K_{1,n}$. 
Then $\gamma_0(G) = |V(G)| = n+1$ and $\rho_0(G) = n$.

\medskip
\noindent\textbf{Sharpness of the bounds $\boldsymbol{\gamma_0'(G)\le\gamma_0(G)/2}$, $\boldsymbol{\tau_0(G) \le \gamma_0(G)-1}$, and $\boldsymbol{\tau_0(G) \le 2\rho_0(G)-1}$.}
For a positive integer $n$, consider the complete graph $G=K_{2n}$.
Then $\gamma_0(G) = |V(G)| = 2n$, while $\tau_0(G) = \tau(G) = 2n-1$ and $\gamma_0'(G) = \rho_0(G) = n$.

\medskip
\noindent\textbf{Sharpness of the bounds $\boldsymbol{\gamma_0'(G)\le \tau_0(G)}$, $\boldsymbol{\gamma_0'(G)\le \rho_0(G)}$, and $\boldsymbol{\gamma_0(G)\le 2\rho_0(G)}$.}
For a positive integer $n$, consider the complete bipartite graph $G=K_{n,n}$, and let $\{X,Y\}$ be a bipartition of $G$.
Then $X$ is a vertex cover in $G$, that is, a distance-$0$ vertex cover, hence, $\tau_0(G)\le |X| = n$. 
Note that $G$ has a perfect matching. 
Since any perfect matching in a graph is an edge cover, we have $\rho_0(G) \le n$.
On the other hand, for any set $F$ of at most $n-1$ edges in $G$ there exists an edge $e$ such that $\dist_{G}(e,F)>0$.
This implies that $\gamma_0'(G)\ge n$.
Furthermore, we have $\gamma_0(G) = |V(G)| = 2n$.
We thus have $n\le \gamma_0'(G)\le \rho_0(G)\le n$ (where the middle inequality holds by \cref{lemma bounds0}), as well as $2n\le \gamma_0(G)\le 2\rho_0(G)\le 2n$, and $n\le \gamma_0'(G)\le \tau_0(G)\le n$,
hence, equalities must hold throughout.

\medskip
\noindent\textbf{Sharpness of the bounds $\boldsymbol{\tau_k(G)\le 2\gamma_k'(G)}$ for all $\boldsymbol{k\ge 0}$.}
Let $k\ge 0$ and let $s$ be a positive integer.
Let $G$ be the disjoint union of $s$ copies $G_1,\ldots,G_s$ of the path $P_{2k+4}$. 
For every $i\in \{1,\dots,s\}$ denote by $e_i$ the unique edge that is at distance at most $k$ from every edge in $G_i$ and let $F=\{e_1,\dots,e_s\}$.
Then $F$ is a distance-$k$ edge dominating set in $G$ with size $s$, hence, $\gamma_k'(G)\le s$.
On the other hand, every vertex in $G_i$ is at distance at most $k$ from at most one of the two end edges.
Hence, every distance-$k$ vertex cover in $G$ contains at least two vertices from each component, implying that $\tau_k(G)\ge 2s$.
Therefore, $\tau_k(G)\ge 2\gamma_k'(G)$.
To get a family of connected graphs, denote by $v_i$ any endpoint of $e_i$ for every $i\in \{1,\dots,s\}$ and construct $G'$ from $G$ by adding to it the edges $v_iv_{i+1}$ for all $i\in \{1,\dots,s-1\}$.
Observe that $F$ is a distance-$k$ edge dominating set also in $G'$, and thus $\gamma_k'(G')\le s$.
Similarly as before, every distance-$k$ vertex cover in $G'$ contains at least two vertices from each $G_i$, implying that $\tau_k(G')\ge 2s$.
Since $\tau_k(G')\le 2\gamma_k'(G')$ by \cref{lemma bounds0}, we infer that $\tau_k(G')= 2\gamma_k'(G') = 2s$.

\medskip
\noindent\textbf{Sharpness of the bounds $\boldsymbol{\gamma'_k(G)\le \tau_k(G)}$,  $\boldsymbol{\tau_k(G)\le \gamma_k(G)}$, and $\boldsymbol{\gamma'_k(G)\le \gamma_k(G)}$ for $\boldsymbol{k\ge 1}$.}
Let $k\ge 1$ and fix a positive integer $s$. 
Let $G$ be the disjoint union of $s$ copies of the cycle $C_{2k+1}$.
Let $G_1,\ldots, G_s$ be the components of~$G$.
Fix a vertex $v_i$ in each component $G_i$ and let $D = \{v_1,\ldots, v_s\}$.
Note that $D$ is a distance-$k$ dominating set in $G$ with size $s$, and, hence, $\gamma_k(G)\le s$.
On the other hand, every distance-$k$ edge dominating set in $G$ contains at least one edge from each component, which implies that $\gamma_k'(G)\ge s$. 
Hence, $\gamma_k'(G) \ge \gamma_k(G)$.
To modify the construction to a family of connected graphs, let $G'$ be the graph obtained from $G$ by adding to it for all $i\in \{1,\ldots,s-1\}$ a new vertex $x_i$ and edges $v_ix_i$, $x_iv_{i+1}$.
Note that since $k\ge 1$, the set $D$ is a distance-$k$ dominating set in $G'$.
However, denoting by $e_i$ the unique edge in $G_i$ at distance $k$ from $v_i$, we see that there is no edge $f$ in $G'$ such that $\dist_{G'}(f,e_i)\le k$ and $\dist_{G'}(f,e_j)\le k$ for $i\neq j$. 
Thus, every distance-$k$ edge dominating set in $G'$ contains at least $s$ edges, implying that $\gamma_k'(G') \ge s = |D| \ge \gamma_k(G')$.
Since $\gamma_k'(G')\le \tau_k(G')\le \gamma_k(G')$ by \cref{lemma bounds0}, we infer that $\gamma_k'(G')= \tau_k(G')= \gamma_k(G') = s$.

\medskip
\noindent\textbf{Sharpness of the bounds $\boldsymbol{\gamma_k'(G)\le \rho_k(G)}$ and $\boldsymbol{\gamma_k(G)\le 2\rho_k(G)}$ for all $\boldsymbol{k\ge 1}$.}
Fix two positive integers $k$ and $s$, and let $G$ be the disjoint union of $s$ copies of the path $P_{2k+2}$.
Denote by $G_1,\ldots,G_s$ the components of~$G$.
Each component $G_i$ contains a unique edge $e_i$ that is at distance at most $k$ from any other vertex. 
Let $F = \{e_1,\ldots, e_s\}$.
Then $F$ is a distance-$k$ edge cover in $G$ with size $s$, implying $\rho_k(G)\le s$.
On the other hand, every distance-$k$ edge dominating set in $G$ contains at least one edge from each component, which implies that $\gamma_k'(G)\ge s$. 
Furthermore, every distance-$k$ dominating set in $G$ has at least two vertices from each component, hence,  $\gamma_k(G)\ge 2s$.
Again, we can modify the construction to a family of connected graphs.
For each $i\in \{1,\ldots, s\}$, let $v_i$ denote a vertex in $G_i$ that is an endpoint of $e_i$.
Let $G'$ be the graph obtained from $G$ by adding to it $s-1$ new vertices $x_1,\dots,x_{s-1}$ and for all $i\in \{1,\ldots,s-1\}$ the edges $v_ix_i$ and $x_iv_{i+1}$.
Note that since $k\ge 1$, the set $F$ is a distance-$k$ edge cover also in the graph $G'$, implying that $\rho_k(G')\le s$.
On the other hand, denoting by $f_i$ the unique edge in $G_i$ at distance $k$ from $v_i$, we see that there is no edge $f$ in $G'$ such that $\dist_{G'}(f,f_i)\le k$ and $\dist_{G'}(f,f_j)\le k$ for $i\neq j$. 
Thus, every distance-$k$ edge dominating set in $G'$ contains at least $s$ edges, implying that $\gamma_k'(G') \ge s = |F| \ge \rho_k(G')$.
Furthermore, denoting by $L$ the set of vertices of degree~$1$ in $G'$, we have that every vertex $u$ of $G'$ is at distance at most $k$ from at most one vertex $v$ in $L$.
This implies that every distance-$k$ dominating set in $G'$ contains at least $|L| = 2s$ vertices, hence, $\gamma_k(G')\ge 2s$.
Combined with the inequalities $\gamma_k'(G')\le \rho_k(G')$ and $\gamma_k(G')\le 2\rho_k(G')$ which hold by \cref{lemma bounds0}, we obtain $s\le \gamma_k'(G')\le \rho_k(G')\le s$ and 
$2s\le \gamma_k(G')\le 2\rho_k(G')\le 2s$,
hence, equalities must hold throughout.

\medskip
\noindent\textbf{Sharpness of the bounds $\boldsymbol{\tau_k(G) \le 2\rho_k(G)}$
for all $\boldsymbol{k}\boldsymbol{\ge} \boldsymbol{1}$.}
Let $k \ge 1$ and fix a positive integer $s$.
Denote by $H$ the graph consisting of two copies of the cycle $C_{2k+1}$ joined by an edge. 
Let $G$ be the disjoint union of $s$ copies of $H$ and denote by $G_1,\dots,G_s$ the components of~$G$.
For each $i\in \{1,\ldots, s\}$, let $e_i$ be the edge in $G_i$ joining the two cycles, and let $F=\{e_1,\dots,e_s\}$.
Since $e_i$ is at distance at most $k$ from every vertex in $G_i$, the set $F$ is a distance-$k$ edge cover in $G$ with size $s$ implying that $\rho_k(G)\le s$.
On the other hand, every distance-$k$ vertex cover in $G$ contains at least two vertices from each component, implying that $\tau_k(G)\ge 2s$.
Hence, $\tau_k(G)\ge 2\rho_k(G)$.
To get a family of connected graphs, denote by $v_i$ one of the endpoints of $e_i$ and define $G'$ to be the graph obtained from $G$ by adding to it edges $v_iv_{i+1}$ for every $i\in\{1,\dots,s-1\}$.
Observe that $F$ is also a distance-$k$ edge cover in $G'$.
On the other hand, every distance-$k$ vertex cover in $G'$ must contain at least two vertices from every $G_i$, implying that $\tau_k(G')\ge 2s$.
Since $\tau_k(G')\le 2\rho_k(G')$ by \cref{lemma bounds0}, we infer that $\tau_k(G')= 2\rho_k(G') = 2s$.

\medskip
\noindent\textbf{Sharpness of the bounds $\boldsymbol{\rho_k(G) \le \gamma_k(G)}$ for all $\boldsymbol{k \ge 1}$.}
Fix two positive integers $k$ and $s$, and let $G$ be the disjoint union of $s$ copies of the path $P_{2k+1}$.
Denote by $G_1,\dots,G_s$ the components of $G$, by $v_i$ the unique vertex in $G_i$ that is at distance at most $k$ from every other vertex in $G_i$ and let $D=\{v_1,\dots,v_s\}$.
Note that $D$ is a distance-$k$ dominating set in $G$ with size $s$, hence, $\gamma_k(G) \le s$.
Observe that every distance-$k$ edge cover in $G$ contains at least one edge from each component, which implies that $\rho_k(G) \ge s$.
Hence, $\rho_k(G)\ge \gamma_k(G)$.
To get a family of connected graphs, let  $G'$ be the graph obtained from $G$ by adding to it for all $i\in \{1,\dots,s-1\}$ a new vertex $x_i$ and edges $v_ix_i$, $x_iv_{i+1}$. 
Note that since $k\ge 1$, the set $D$ is a distance-$k$ dominating set in $G'$, hence, $\gamma_k(G')\le s$.
On the other hand, if we denote by $u_i$ one of the vertices in $G_i$ that is at distance exactly $k$ from $v_i$, then there is no edge $f$ in $G'$ such that $\dist_{G'}(f, u_i)\le k$ and $\dist_{G'}(f, u_j)\le k$ for $i\neq j$. 
Therefore, every distance-$k$ edge cover in $G'$ contains at least $s$ edges, implying that $\rho_k(G')\ge s$.
Combined with the inequality $\rho_k(G')\le \gamma_k(G')$, we obtain $\rho_k(G') = \gamma_k(G') = s$.

\medskip
Altogether, this shows that all the bounds presented in \cref{lemma bounds} are sharp, even when restricted to the case of connected graphs and for arbitrarily large values of the corresponding invariants. 
This completes the proof of the theorem.
\end{proof}

\section{\NP-completeness results}\label{sec:NP-completeness}

In this section, we develop \NP-completeness results for the distance-based variants of the four problems for $H$-free graphs where $H$ has some specific properties.
More precisely, we show that the problems are \NP-complete for $H$-free graphs when $H$ contains 
an induced claw or a cycle, as well as in some special cases when $H$ is a linear forest.

Whenever possible, we do not consider each problem separately but split the four types of problems into two pairs, corresponding to either the two rows or to the two columns of \cref{table:the-four-problems}.
All four decision problems lie in \NP: a vertex or edge set is a polynomial-size certificate, and its coverage can be checked by breadth-first search. 
To describe the reductions, we first introduce some unifying terminology.

\begin{definition}
Let $i\in \{1,2\}$, let $j$ be a positive integer, and let $k$ be a nonnegative integer.
We say that a set $\mathcal P$ of $i$-vertex paths in a graph $G$ is a \emph{distance\=/$k$ $P_j$\=/dominating $P_i$-set} in $G$ if for every $j$-vertex path $P$ in $G$ there exists an $i$-vertex path $Q$ in $\mathcal P$ such that $\dist_G(V(P),V(Q))\le k$.
When $i = 1$, we call the set of vertices appearing in paths in $\mathcal P$ a \emph{distance\=/$k$ $P_j$\=/dominating vertex set}.
Similarly, when $i=2$, we call the set of edges appearing in paths in $\mathcal P$ a \emph{distance\=/$k$ $P_j$\=/dominating edge set}.
We denote by $\gamma^{i,j}_k(G)$ the minimum size of a distance\=/$k$ $P_j$\=/dominating $P_i$-set (or $\infty$, if such a set does not exist).
\end{definition}

\begin{observation}\label{observation j = 1 and j = 2}
For $j = 1$, a distance\=/$k$ $P_j$\=/dominating vertex set is exactly a {\dvds}, and for $j = 2$, a distance\=/$k$ $P_j$\=/dominating vertex set is exactly a {\dvc}.
Similarly, for $j = 1$, a distance\=/$k$ $P_j$\=/dominating edge set is exactly a {\dec}, and for $j = 2$, it is exactly a {\deds}.
For reference, we summarize these concepts in \Cref{table:the-four-problems-with-i-and-j}.
Moreover, for every graph $G$ and nonnegative integer $k$, we have the following:
\[
\gamma_k^{i,j}(G) = \left\{\begin{array}{ll}
    \gamma_k(G) & \text{if } (i,j) = (1,1)\,,\\
    \tau_k(G) & \text{if } (i,j) = (1,2)\,,\\
    \rho_k(G) & \text{if } (i,j) = (2,1)\,, \\
    \gamma'_k(G) & \text{if } (i,j) = (2,2)\,. 
\end{array}\right.
\]
\end{observation}

\begin{table}[!h]
\begin{center}
\def\arraystretch{1.25}
\begin{tabular}{|c|c|c|}
  \hline
 & $i = 1$ &  $i = 2$ \\ 
  \hline
  $j = 1$  & distance-$k$ dominating set &  distance-$k$ edge cover\\
  \hline
  $j = 2$  & distance-$k$ vertex cover & distance-$k$ edge dominating set \\
  \hline
\end{tabular}
\caption{The four distance covering and domination problems as distance\=/$k$ $P_j$\=/dominating $P_i$-sets.}\label{table:the-four-problems-with-i-and-j}
\end{center}
\end{table}

\subsection{When \texorpdfstring{$H$}{H} contains an induced claw}\label{subsec:claw}

To get the \NP-completeness results for $H$-free graphs when $H$ contains an induced claw, we consider some properties of the four variants in the class of line graphs.
Furthermore, we show \NP-completeness results for the problems for line graphs, which in turn implies the \NP-completeness results for $H$-free graphs when $H$ contains an induced claw.

The following lemma is a useful tool for relating the distances between edges of a graph with the distances of the corresponding vertices of its line graph.

\begin{lemma}\label{claim-distance in linegraph}
Let $G$ be a graph and $H$ its line graph, that is, $H=L(G)$. 
Then, for any two distinct edges $e,f\in E(G),$ we have $\dist_H(e,f)=\dist_G(e,f)+1$.
\end{lemma}

\begin{proof}
Let $P_G$ be a shortest path in $G$ from an endpoint of $e$ to an endpoint of $f$.
In particular, $P_G$ contains exactly one vertex from $e$ and one vertex in $f$.
Let $P_H$ be the path in $H$ with endpoints $e$ and $f$, and whose internal vertices correspond to the edges of $P_G$.
By the definition of $P_G$, $\dist_G(e,f) = |E(P_G)|$.
On the other hand, we have that $\dist_H(e,f) \leq |E(P_H)| = |V(P_H)|-1 = (|E(P_G)|+2) -1 = \dist_G(e,f) +1$.

For the converse direction, let $P_H$ be a shortest path in $H$ between $e$ and $f$. 
Every vertex of $P_H$ corresponds to an edge of $G$.
Let $P_G$ be the path in $G$ whose edges correspond to the internal vertices of $P_H$.
Then, $P_G$ contains exactly one vertex incident with $e$ and exactly one vertex incident with $f$.
Thus, $\dist_G(e,f) \leq |E(P_G)| = |V(P_H)| - 2 = (|E(P_H)|+1) - 2 = \dist_H(e,f) - 1$.
\end{proof}

We consider two possible cases depending on whether we dominate (at distance) with vertices or edges.

\subsubsection*{Dominating with vertices}

To show the \NP-completeness results of {\DVDS} and {\DVC} for a fixed integer $k\ge 1$ in the class of line graphs, we propose a polynomial-time reduction from the \textsc{Edge Dominating Set} problem, which was shown to be \NP-complete by \citeauthor{MR579424}~\cite{MR579424} and \citeauthor{horton1993minimum}~\cite{horton1993minimum}.
First, we define the following construction.

\begin{construction}\label{G+t triangle construction}
Let $G$ be a graph and $t$ a positive integer.
We define $G'$ by taking, for each edge $e=uv\in E(G)$, a new disjoint path $P_e$ of order $t$ and joining one endpoint of $P_e$ to both $u$ and~$v$.
We call \emph{$e$-paw} the subgraph of $G'$ induced by $V(P_e) \cup \{u,v\}$.
See \cref{G+t triangle} for an example.
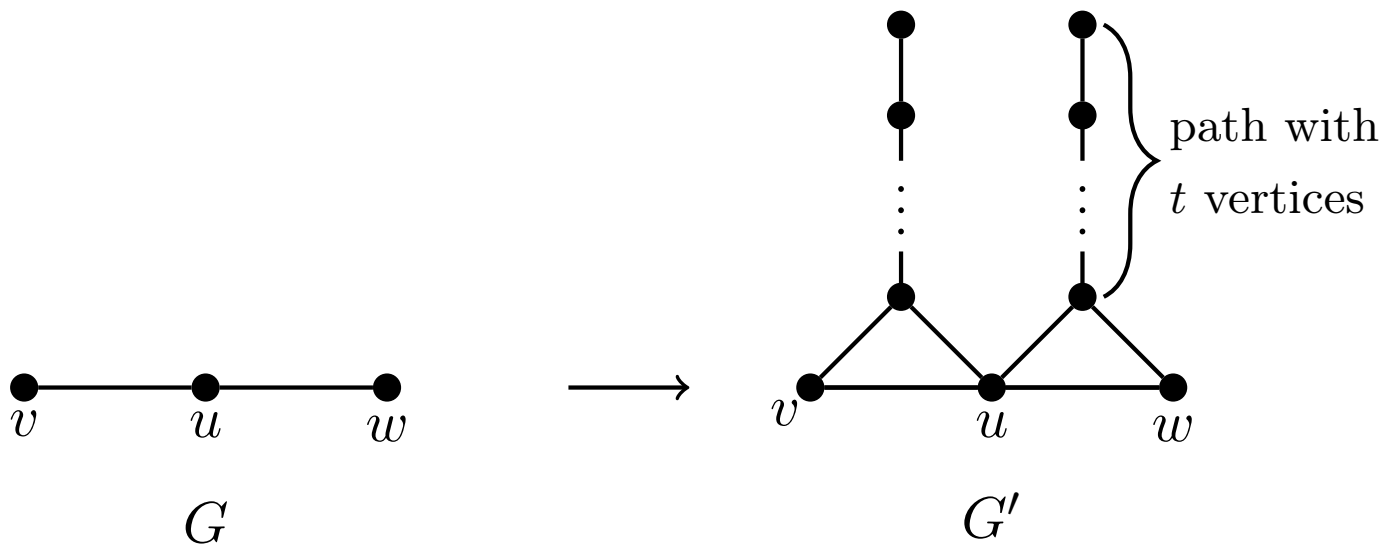
\begin{figure}[!th]
    \centering
\begin{tikzpicture}[xscale=0.8,yscale=0.6,thick]
\tikzset{every node/.style={draw,circle,fill=black,inner sep=0pt,minimum size=4.5pt}}
\begin{scope}
    \node[label={below:$v$}] (v) at (-1.5,0){};
    \node[label={below:$u$}] (u) at (0,0){};
    \node[label={below:$w$}] (w) at (1.5,0){};
    \draw (v) to (u);
    \draw (w) to (u);
    \node[draw=none ,fill=none, label={$G$}] (G) at (0, -2){};
\end{scope}
\draw[thick,->] (3,0)--(4,0);
\begin{scope}[xshift = 5cm]

    \node[draw=none ,fill=none, label={$G'$}] (GG) at (1.5, -2){};
    \node[label={below left:$v$}] (u0) at (0,0) {};

    \node[label={below:$u$}] (w0) at (1.5,0) {};
    
    \node[] (w3) at (.75,4) {}; \node[] (w2) at (.75,3) {}; \node[] (w1) at (.75,1) {}; 
    \draw (w0) to (w1); 
    \draw (u0) to (w1); 
    \draw (w2) to (w3); 
    \draw (.75,1) to (.75,1.5); \draw (.75,3) to (.75,2.5);
    \node[draw=none,fill=none,label={$\vdots$}] (tw) at (.75,1.5){};

    \node[label={below:$w$}] (v0) at (3,0) {};
    \node[] (v3) at (2.25,4) {};
    \node[] (v2) at (2.25,3) {}; 
    \node[] (v1) at (2.25,1) {}; 
    \draw (v0) to (v1); 
    \draw (v2) to (v3); 
    \draw [decorate,decoration={brace,amplitude=10pt},xshift=5pt,yshift=0pt] (2.25,4) -- (2.25,1) node [draw=none,fill=none,midway,xshift=7pt,label={[align=left]right:{\footnotesize path with\\\footnotesize $t$ vertices}}] {};
    \draw (2.25,1) to (2.25,1.5); \draw (2.25,3) to (2.25,2.5);
    \node[draw=none,fill=none,label={$\vdots$}] (t) at (2.25,1.5){};
    \draw[] (v0) to (u0);
    \draw[] (v0) to (w0);
    \draw[] (w0) to (u0);
    \draw[] (v1) to (w0);
\end{scope}
\end{tikzpicture}
\caption{A graph $G$ (left) and the graph $G'$ obtained from \cref{G+t triangle construction} $G$ and $t$ (right), for some integer $t\geq0$.}
\label{G+t triangle}
\end{figure}
\end{construction}

\begin{lemma}\label{gammak1j reduction from edge dominating set}
Let $G$ be a graph without isolated vertices, and $k\ge2$ and $j\ge1$ integers.
Let $G'$ be the graph obtained from \cref{G+t triangle construction} given $G$ and $t=k+j-1$, and let $H=L(G')$.
Then, $\gamma^{1,j}_k(H)=\gamma'(G)$.
\end{lemma}

\begin{proof}
For each edge $e=uv\in E(G)$, label the vertices of $P_e$ in order as $a_{e,1}\ldots,a_{e,t}$, with $a_1$ adjacent to $u$ and $v$ in $G'$.
Let $W_e\subseteq V(H)$ be the set of vertices corresponding to the edges of the $e$-paw.
Denote by $b_{e,u}$ and $b_{e,v}$ the vertices of $H$ corresponding to $ua_{e,1}$ and $va_{e,1}$, respectively, and by $c_{e,i}$ the vertex corresponding to $a_{e,i} a_{e,i+1}$, for $1\le i\le t-1$.
Thus, $W_e=\{e,b_{e,u},b_{e,v}\}\cup\{c_{e,i}:1\le i\le t-1\}$, and the latter set induces a path in $H$ with vertices in increasing order of $i$.
The vertices $b_{e,u}$ and $b_{e,v}$ are adjacent to each other, to $e$, and to $c_{e,1}$.
Furthermore, every vertex outside $W_e$ that has a neighbor in $W_e$ is adjacent to $e$.

Let $F$ be an edge dominating set in $G$ with size $\gamma'(G)$.
Let $D$ be the set of vertices in $H$ that correspond to edges in $F$.
We claim that $D$ is a \dvj[k] in $H$.
Every vertex of $H$ corresponding to an edge of $G$ is at distance at most one from $D$.
For every edge $e=uv\in E(G)$, at least one of $u$ and $v$ is incident with an edge in $F$.
Hence, at least one of $b_{e,u}$ and $b_{e,v}$ is adjacent to a vertex in $D$.
It follows that both $b_{e,u}$ and $b_{e,v}$ are at distance at most two from $D$, and that $\dist_H(c_{e,i},D)\le i+1$ for every $1\le i\le t-1$.
Let $Q$ be an arbitrary $j$-vertex path in $H$.
If $Q$ contains a vertex corresponding to an edge of $G$, or a vertex $b_{e,u}$ or $b_{e,v}$ for some $e=uv\in E(G)$, then $\dist_H(V(Q),D)\le2\le k$.
Otherwise, $Q$ is a subpath of the path induced by $\{c_{e,i}:1\le i\le t-1\}$ for some $e\in E(G)$.
Let $i$ be the smallest index such that $c_{e,i}\in V(Q)$.
Since $Q$ has $j$ vertices, we have $i\le t-j=k-1$.
Consequently, $\dist_H(V(Q),D)\le\dist_H(c_{e,i},D)\le i+1\le k$.
Hence, $D$ is a \dvj[k] in $H$ with size $|D|=|F|=\gamma'(G)$, implying that $\gamma_k^{1,j}(H)\le\gamma'(G)$.

Let $D$ be a minimum \dvj[k] in $H$ that minimizes the number of its vertices corresponding to edges in $E(G')\setminus E(G)$.
Suppose that $D$ contains such a vertex $x$.
Let $e=uv\in E(G)$ be the edge whose paw contains that edge, and let $D'=(D\setminus\{x\})\cup\{e\}$.
We claim that $D'$ is a \dvj[k] in $H$.
Let $Q$ be a $j$-vertex path in $H$.
Suppose first that $V(Q)\cap W_e\ne\emptyset$.
If $Q$ contains $e$, $b_{e,u}$, or $b_{e,v}$, then $\dist_H(V(Q),e)\le1\le k$.
Otherwise, $Q$ is a subpath of the path induced by $\{c_{e,i}:1\le i\le t-1\}$, since none of these vertices has a neighbor outside $W_e$.
As above, $Q$ contains a vertex $c_{e,i}$ with $i\le k-1$, and $\dist_H(c_{e,i},e)=i+1\le k$.
Thus, in either case, $\dist_H(V(Q),D')\le k$.
Suppose now that $V(Q)\cap W_e=\emptyset$.
Every path from $V(Q)$ to $x$ has a vertex outside $W_e$ that is adjacent to $e$ immediately before entering $W_e$.
It follows that $\dist_H(V(Q),e)\le\dist_H(V(Q),x)$, and, hence, $\dist_H(V(Q),D')\le\dist_H(V(Q),D)\le k$.
Thus, $D'$ is a \dvj[k] with size $|D'|\le|D|$, so it is also minimum.
However, $D'$ has fewer vertices corresponding to edges in $E(G')\setminus E(G)$ than $D$, contradicting the choice of $D$.
Therefore, every vertex in $D$ corresponds to an edge of $G$.
Let $F\subseteq E(G)$ be the set of these edges.
We claim that $F$ is an edge dominating set in $G$.

Let $e=uv\in E(G)$ be arbitrary, and let $Q$ be the subgraph of $H$ induced by $\{c_{e,i}:k-1\le i\le t-1\}$.
Since $k\ge2$, the first index $k-1$ is at least one.
The indices from $k-1$ to $t-1=k+j-2$ give $j$ consecutive vertices of the path induced by $\{c_{e,i}:1\le i\le t-1\}$, so $Q$ is a $j$-vertex path.

The paths appended to edges of $G$ do not shorten distances between vertices of $G$.
Every path in $G'$ from a vertex $a_{e,i}$ with $i\le t-1$ to a vertex of $G$ must contain $u$ or $v$.
Reaching either of these vertices from $a_{e,i}$ takes exactly $i$ edges.
Thus, for for every $f\in F$, it holds that $\dist_{G'}(a_{e,i} a_{e,i+1},f)=\dist_{G'}(a_{e,i},f)=i+\dist_G(e,f)$. 
By \cref{claim-distance in linegraph}, $\dist_H(c_{e,i},f)=i+\dist_G(e,f)+1$.
Taking the minimum over the indices of the vertices of $Q$ gives $\dist_H(V(Q),f)=k+\dist_G(e,f)$.
Consequently, $\dist_H(V(Q),D)=k+\dist_G(e,F)$.
Since $D$ is a \dvj[k], the left-hand side is at most $k$, and thus $\dist_G(e,F)=0$.
Therefore, $F$ is an edge dominating set in $G$ with size $|F|=|D|$, implying that $\gamma'(G)\le\gamma_k^{1,j}(H)$.
\end{proof}

Now that we have \cref{gammak1j reduction from edge dominating set}, we can easily derive the following theorem.

\begin{theorem}\label{DVC and DDS NP-complete line graphs}
For every integer $k \geq 1$, {\DVDS} and {\DVC} are \NP-complete in the class of line graphs.
\end{theorem}

\begin{proof}
Let $G$ be a graph without isolated vertices.
Consider first the case when $k=1$.
Since $\gamma_1(L(G))=\gamma'(G)$, \textsc{Edge Dominating Set} reduces to {\DVDS[1]} on line graphs.
For {\DVC[1]}, let $G'$ be the graph obtained from $G$ by adding, for every $v\in V(G)$, a new vertex $v'$ whose only neighbor is $v$, and let $H=L(G')$.
We claim that $\tau_1(H)=\gamma'(G)$.
Let $I\subseteq V(H)$ be the set of vertices corresponding to the edges $vv'$ for $v\in V(G)$.
Note that $I$ is an independent set in $H$.
Let $F$ be an edge dominating set in $G$ with size $\gamma'(G)$, and let $D\subseteq V(H)$ be the set of vertices corresponding to edges in $F$.
Every vertex in $V(H)\setminus I$ is at distance at most one from $D$.
Since every edge of $H$ has an endpoint in $V(H)\setminus I$, we obtain that $D$ is a \dvc[1] in $H$, implying that $\tau_1(H)\le\gamma'(G)$.

Conversely, let $D$ be a minimum \dvc[1] in $H$ that minimizes $|D\cap I|$.
Suppose that $D$ contains a vertex $vv'\in I$.
Since $G$ has no isolated vertices, there exists an edge $e\in E(G)$ incident with $v$.
Observe that $N_H[vv']\subseteq N_H[e]$.
Thus, replacing $vv'$ by $e$ gives a \dvc[1] with size at most $|D|$ and one fewer vertex in $I$, contradicting the choice of $D$.
Therefore, every vertex in $D$ corresponds to an edge of $G$.
Let $F\subseteq E(G)$ be the set of these edges.
Suppose that some edge $e=uv\in E(G)$ does not share an endpoint with any edge in $F$.
Then, the vertices of $H$ corresponding to $e$ and $uu'$ are both at distance greater than one from $D$.
This contradicts the fact that $\{e,uu'\}$ is an edge of $H$ and $D$ is a \dvc[1].
Hence, $F$ is an edge dominating set in $G$ with size $|F|=|D|$, implying that $\gamma'(G)\le\tau_1(H)$.
This proves the claimed equality.

Now let $k\ge2$ and $j\in\{1,2\}$.
Let $G'$ be the graph obtained from \cref{G+t triangle construction} given $G$ and $t=k+j-1$, and let $H=L(G')$.
By \cref{gammak1j reduction from edge dominating set}, $G$ has an edge dominating set with size at most $\ell$ if and only if $H$ has a {\dvj} with size at most~$\ell$.
Recall that, by \cref{observation j = 1 and j = 2}, a {\dvj} is a {\dvds} if $j=1$ and a {\dvc} if $j=2$.
All the constructions above can be performed in polynomial time for fixed $k$.
Since \textsc{Edge Dominating Set} is \NP-complete, and both {\DVDS} and {\DVC} belong to \NP, the claimed \NP-completeness follows for every $k\ge1$.
\end{proof}

Since line graphs are claw-free, we obtain the following corollary.

\begin{corollary}\label{DVC and DVDS NP-complete claw-free}
Let $H$ be a graph containing a claw as an induced subgraph.
Then, for every integer $k \geq 1$, {\DVC} and {\DVDS} are \NP-complete on $H$-free graphs.
\end{corollary}

\subsubsection*{Dominating with edges}

Now we prove similar results for {\DEC} and {\DEDS}, this time using a polynomial-time reduction from the problem of deciding if a given graph has a \emph{$P_3$ factor}, that is, a spanning subgraph whose components are isomorphic to $P_3$.
We also need the following more general notion.
A \emph{$P_3$ cover} of a graph $G$ is a set of $3$-vertex paths in $G$ such that each vertex of the graph is contained in at least one of these paths; we denote by $\Lambda(G)$ the minimum size of a $P_3$ cover in $G$ (or $\infty$ if $G$ does not have a $P_3$ cover).

\begin{construction}\label{G+t construction}
Let $G$ be a graph and $t$ a positive integer.
We define the graph $G'$ obtained from $G$ by appending to every vertex $v\in V(G)$ a path $P_v$ of order $t$.
We call \emph{$v$-path} the path in $G'$ with vertex set $V(P_v) \cup \{v\}$.
See \cref{G+t graph} for an example.
\begin{figure}[!th]
    \centering
\begin{tikzpicture}[xscale=0.8,yscale=0.6,thick]
\tikzset{every node/.style={draw,circle,fill=black,inner sep=0pt,minimum size=4.5pt}}
\begin{scope}
    \node[label={below:$v$}] (v) at (-1.5,0){};
    \node[label={below:$u$}] (u) at (0,0){};
    \node[label={below:$w$}] (w) at (1.5,0){};
    \draw (v) to (u);
    \draw (w) to (u);
    \node[draw=none ,fill=none, label={$G$}] (G) at (0, -2){};
\end{scope}
\draw[thick,->] (3,0)--(4,0);
\begin{scope}[xshift = 5cm]

    \node[draw=none ,fill=none, label={$G'$}] (GG) at (1.5, -2){};
    \node[label={below:$v$}] (u0) at (0,0) {};
    \node[] (u3) at (0,4) {}; \node[] (u2) at (0,3) {}; \node[] (u1) at (0,1) {}; 
    \draw (u0) to (u1); 
    \draw (u2) to (u3); 
    \draw (0,1) to (0,1.5); \draw (0,3) to (0,2.5);
    \node[draw=none,fill=none,label={$\vdots$}] (tu) at (0,1.5){};

    \node[label={below:$u$}] (w0) at (1.5,0) {};
    \node[] (w3) at (1.5,4) {}; \node[] (w2) at (1.5,3) {}; \node[] (w1) at (1.5,1) {}; 
    \draw (w0) to (w1); 
    \draw (w2) to (w3); 
    \draw (1.5,1) to (1.5,1.5); \draw (1.5,3) to (1.5,2.5);
    \node[draw=none,fill=none,label={$\vdots$}] (tw) at (1.5,1.5){};

    \node[label={below:$w$}] (v0) at (3,0) {};
    \node[] (v3) at (3,4) {}; \node[] (v2) at (3,3) {}; 
    \node[] (v1) at (3,1) {}; 
    \draw (v0) to (v1); 
    \draw (v2) to (v3); 
    \draw [decorate,decoration={brace,amplitude=10pt},xshift=5pt,yshift=0pt] (3,4) -- (3,1) node [draw=none,fill=none,midway,xshift=7pt,label={[align=left]right:{\footnotesize path with\\\footnotesize $t$ vertices}}] {};
    \draw (3,1) to (3,1.5); \draw (3,3) to (3,2.5);
    \node[draw=none,fill=none,label={$\vdots$}] (t) at (3,1.5){};
    \draw[] (v0) to (u0);
    \draw[] (v0) to (w0);
    \draw[] (w0) to (u0);
\end{scope}
\end{tikzpicture}
\caption{A graph $G$ (left) and the graph $G'$ obtained from \cref{G+t construction} given $G$ and $t$ (right), for some integer $t\geq0$.}
\label{G+t graph}
\end{figure}
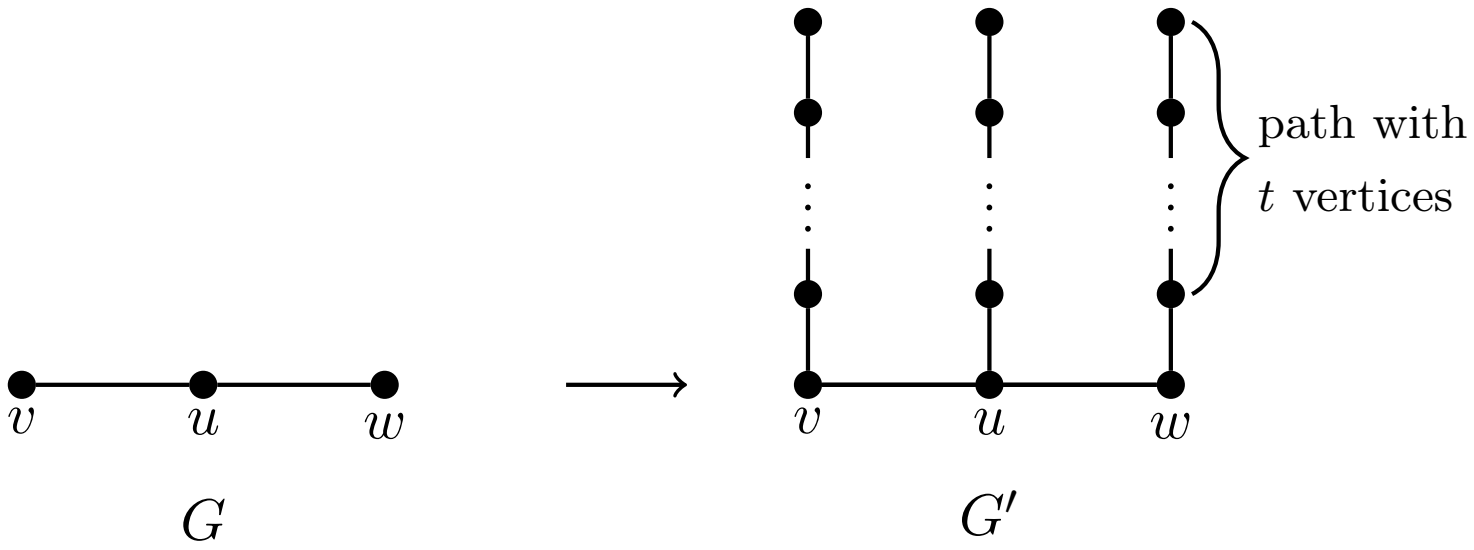
\end{construction}

\begin{lemma}\label{gammak2j reduction from p3-cover}
Let $G$ be a graph without isolated vertices and edges, $k\ge 1$ and $j\ge 1$ integers. 
Let $G'$ be the graph obtained from \cref{G+t construction} given $G$ and $t=k+j-1$, and let $H=L(G')$.
Then, $\gamma^{2,j}_k(H)=\Lambda(G)$.
\end{lemma}

\begin{proof}
Let $\mathcal{P}$ be a $P_3$ cover in $G$ with size $\Lambda(G)$.
Let $F$ be the set of edges in $H$ that correspond to the 3-vertex paths in $\mathcal{P}$.
We claim that $F$ is a {\dej} in $H$.
Let $Q$ be an arbitrary $j$-vertex path in $H$.
Note that, for every $v \in V(G)$, the endpoint different from $v$ in $V(G')$ of the $v$-path is at distance exactly $k+j-1$ from $V(G)$.
This implies that every $(j+1)$-vertex path in $G'$ is at distance at most $k-1$ from $V(G)$.
Equivalently, every $(j+1)$-vertex path in $G'$ contains an edge that is at distance at most $k-1$ from $V(G)$.
Let $Q'$ be the set of edges in $G'$ that correspond to vertices of $Q$.
If $Q'$ contains an edge that is also an edge of $G$, then $\dist_{H}(Q, F) \le \dist_{G}(Q', \mathcal{P}) +1 \le 1\le k$, which follows from \cref{claim-distance in linegraph} and the fact that $\mathcal{P}$ is a $P_3$ cover in~$G$.
On the other hand, if $Q'$ contains only edges that are not in $G$, then $Q'$ is a subset of the edges of a $v$-path for some $v\in V(G)$.
Moreover, the edges of $Q'$ correspond to a $(j+1)$-vertex path in $G'$.
Recall that every $(j+1)$-vertex path in $G'$ is at distance at most $k-1$ from $V(G)$, and, hence, from $\mathcal P$.
Let $e\in Q'$ be such that $\dist_{G'}(e, \mathcal P)$ is minimal.
Choose an edge $f$ belonging to a path in $\mathcal P$ such that $\dist_{G'}(e,f)\le k-1$. Such an edge exists because every vertex of $G$ lies on a path in $\mathcal P$. The vertex of $H$ corresponding to $f$ is incident with an edge of $F$.
By \cref{claim-distance in linegraph} we have that $\dist_H(e,f)=\dist_{G'}(e,f)+1\le k-1+1=k$, and thus, $\dist_H(Q,F)\le \dist_H(e, F)\le \dist_H(e,f)\le k$.
Hence, $F$ is a \dej[k] in $H$ with size $|F|=|\mathcal P|=\Lambda(G)$, implying that $\gamma_k^{2,j}(H)\le \Lambda(G)$.

Let $F$ be a minimum \dej[k] in $H$.
Suppose that $F$ contains an edge $\hat{e} \in E(H)$ with an endpoint $x$ that corresponds to an edge in $E(G') \setminus E(G)$.
Then, there exists a vertex $v \in V(G)$ such that $x$ is an edge of the $v$-path.
Since $G$ does not contain isolated vertices or edges, $v$ belongs to some 3-vertex path $P$ with $V(P)\subseteq V(G)$.
Let $\hat{f}$ be the edge in $H$ that corresponds to $P$ in $G$ and let $F'=(F\setminus \{\hat{e}\}) \cup \{\hat{f}\}$.
We claim that $F'$ is a \dej[k] in $H$.
Let $Q$ be a $j$-vertex path in $H$.
If $Q$ contains only vertices that belong to edges of the $v$-path, then $\dist_H(V(Q), F') \leq \dist_H(V(Q), \hat{f})\le k$.
Otherwise, $\dist_H(V(Q), \hat{f}) \leq \dist_H(V(Q), \hat{e})$, which implies that $\dist_H(V(Q), F') \leq \dist_H(V(Q), F) \leq k$.
We obtain that $F'$ is a \dej[k] with size $|F'| \leq |F|$.
Therefore, we may assume without loss of generality that $F$ is a minimum \dej[k] in $H$ whose edges have only endpoints that correspond to edges in~$G$.
Let $\mathcal{P}$ be the set of 3-vertex paths in $G'$ that correspond to edges in $F$.
Observe that every $P\in \mathcal P$ is such that $V(P)\subseteq V(G)$.
We claim that $\mathcal{P}$ is a $P_3$ cover in~$G$.
Let $v\in V(G)$ be arbitrary and $Q'$ be the unique $(j+1)$-vertex path contained in the $v$-path in $G'$ that is the furthest away from $v$.
Note that $\dist_{G'}(Q',v) = k-1$.
Let $e$ be the edge of $Q'$ at distance exactly $k-1$ from $v$ in $G'$.
We define $Q$ to be the $j$-vertex path in $H$ that corresponds to $Q'$.
Note that $\dist_H(e, F) = \dist_H(V(Q), F)$, as no edge from the $v$-path is incident to any edge in $F$.
Since $F$ is a \dej[k] we have that $\dist_H(V(Q), F) \le k$ which implies that $\dist_H(e, F)\le k$. 
Hence, there exists a vertex $f\in V(H)$ incident to an edge in $F$, such that $\dist_H(e,f) \le k$.
By \cref{claim-distance in linegraph}, we have that $\dist_{G'}(e,f) = \dist_H(e,f)-1\le k-1$.
Note that $f$ is incident to an edge in $F$, hence, $f$ belongs to a 3-vertex path from $\mathcal P$ and $\dist_{G'}(e,\mathcal P) \le \dist_{G'}(e,f) \leq k-1$.
Since $\dist_{G'}(e,V(G)) = \dist_{G'}(e,v)$ we have that $\dist_{G'}(e, \mathcal{P})= \dist_{G'}(e, v) + \dist_{G'}(v,\mathcal{P})$.
Then $\dist_{G}(v, \mathcal{P})\le \dist_{G'}(v,\mathcal{P}) = \dist_{G'}(e, \mathcal{P})-\dist_{G'}(v, e) \le k-1-(k-1)=0$.
Hence, $\mathcal{P}$ is a $P_3$ cover in $G$ with size $|\mathcal{P}|=|F|=\gamma_k^{2,j}(H)$, implying that $\Lambda(G)\le \gamma^{2,j}_k(H)$.
\end{proof}

We can easily derive the following result from \cref{gammak2j reduction from p3-cover}.

\begin{theorem}\label{DEC and DEDS NP-complete line graphs}
For every integer $k \geq 1$, {\DEC} and {\DEDS} are \NP-complete in the class of line graphs.
\end{theorem}
\begin{proof}
Let $G$ be a graph without isolated vertices and edges.
Fix two integers $k \geq 1$ and $j \in \{1,2\}$.
Let $G'$ be the graph obtained from \cref{G+t construction} given $G$ and $t=k+j-1$, and let $H=L(G')$.
Note that $H$ can be obtained in polynomial time.
Observe that $G$ has a $P_3$ factor if and only if $G$ admits a $P_3$ cover with size at most $\frac{|V(G)|}{3}$.
Since deciding if a given graph has a $P_3$ factor is \NP-complete, as shown by \citeauthor{MR707416}~\cite{MR707416}, we infer that deciding if $G$ has a $P_3$ cover with size at most $\frac{|V(G)|}{3}$ is \NP-complete.
According to \cref{gammak2j reduction from p3-cover}, $G$ contains a $P_3$ cover with size at most ~$\ell = \frac{|V(G)|}{3}$ if and only if $H$ contains a {\dej} with size at most~$\ell$.
Following \cref{observation j = 1 and j = 2}, a {\dej} is a {\dec} if $j=1$ and a {\deds} if $j=2$, and thus we conclude that {\DEC} and {\DEDS} are \NP-complete in the class of line graphs.
\end{proof}

As line graphs are claw-free, we readily obtain the following corollary.

\begin{corollary}\label{DEC and DEDS NP-complete claw-free}
Let $H$ be a graph containing a claw as an induced subgraph.
Then, for every integer $k \geq 1$, {\DEC} and {\DEDS} are \NP-complete on $H$-free graphs.
\end{corollary}

\subsection{When \texorpdfstring{$H$}{H} contains a cycle}\label{subsec:cycle}

We now generalize the well-known fact, observed first by Poljak in~\cite{MR351881}, that a double subdivision of an edge increases the minimum size of a vertex cover by exactly one.
In fact, we are able to derive analogous results for all four distance covering and domination invariants studied in this paper.

Similarly as in \cref{subsec:claw}, we consider the two possible cases depending on whether we dominate (at distance) with vertices or edges.

\subsubsection*{Dominating with vertices}

\begin{lemma}\label{Poljak for i=1}
Fix two integers $j\in \{1,2\}$ and $k\ge 0$.
Let $G$ be a graph, $e\in E(G)$, and $G'$ be the graph obtained from $G$ by subdividing the edge $e$ exactly $2k+j$ times.
Then
$\gamma_k^{1,j}(G') = \gamma_k^{1,j}(G) + 1$.
\end{lemma}

\begin{proof}
Recall that a set $D\subseteq V(G)$ is a distance\=/$k$ $P_j$\=/dominating vertex set in $G$ if every $j$-vertex path $P$ in $G$ satisfies $\dist_G(V(P),D)\le k$. 

Let us denote the endpoints of $e$ by $u$ and $v$, let $R$ be the path between $u$ and $v$ in $G'$ obtained from the subdivision of the edge $e=\{u,v\}$ in~$G$, and let $X$ be the set of internal vertices of $R$.
Label the elements of $X$ as $X=\{x_1,\dots,x_{2k+j}\}$ so that $u$ is adjacent to $x_1$, vertex $x_i$ is adjacent to $x_{i+1}$ for every $i\in \{1,\dots,2k+j-1\}$, and $x_{2k+j}$ is adjacent to $v$.

Let $D$ be a distance\=/$k$ $P_j$-dominating vertex set in~$G$ with size $\gamma_k^{1,j}(G)$.
We may assume without loss of generality that $\dist_G(u, D)\ge \dist_G(v,D)$, since otherwise we can relabel $u$, $v$, and the vertices $x_i$, for $i\in \{1,\dots,2k+j\}$, accordingly.
Let $d=\dist_G(v, D)$ and $D'=D\cup\{x_{d+1}\}$.
We claim that $D'$ is a distance\=/$k$ $P_j$\=/dominating vertex set in $G'$.
Suppose for a contradiction that there exists a $j$-vertex path $P$ in $G'$ such that $\dist_{G'}(V(P), D')>k$.
We consider two cases depending on whether $V(P)\subseteq V(G)$ or not.
Consider first the case where $V(P)\subseteq V(G)$. 
Let $Q$ be a shortest path in $G$ from $V(P)$ to $D$.
Then $Q$ has length at most $k$ and the assumption that $V(P)\subseteq V(G)$ implies that $Q$ contains the edge $\{u,v\}$, for otherwise we would have $\dist_{G'}(V(P), D')\le \dist_G(V(P), D)\le k$.
Recall that we assumed that $\dist_G(u,D)\ge \dist_G(v,D)$.
This implies that $\dist_G(u,D)=\dist_G(v,D)+1$, and, hence, $\dist_G(V(P), v)=\dist_G(V(P),u)+1$.
Note that $\dist_{G}(V(P),u)+\dist_G(u,v)+\dist_G(v,D) = \dist_{G}(V(P),D)\le k$, which implies that $\dist_G(V(P),u)\le k-d-1$, since $\dist_G(u,v)= 1$ and $\dist_G(v,D) = d$.
However, $\dist_{G'}(u,x_{d+1})=d+1$, which implies that 
\[\begin{array}{rcl}
  \dist_{G'}(V(P), D') & \leq &\dist_{G'}(V(P), x_{d+1})  \le \dist_{G'}(V(P),u)+\dist_{G'}(u,x_{d+1})\\
  & \le & (k-d-1)+(d+1)=k,
\end{array}\]
 a contradiction.
Now, assume that $V(P)\nsubseteq V(G)$. 
Then $V(P)\cap X \ne \emptyset$, that is, $P$ contains a vertex $x_i\in X$. %
If $i\ge k+d+j+1$, then $\dist_{G'}(x_i, v)\le k-d,$ and, hence, $\dist_{G'}(x_i, D')\le \dist_{G'}(x_i, D)\le \dist_{G'}(x_i,v)+\dist_{G'}(v, D)\le (k-d)+d=k$.
Furthermore, if $i\le d+1$, then $\dist_{G'}(x_i, x_{d+1})\le d \le k$, and if $d+2\le i\le k+d+1$, then $\dist_{G'}(x_i, x_{d+1})\le k$.
Thus, there are only $j-1$ vertices in $X$ that are at distance more than $k$ from $D'$, namely vertices in the set $\{x_q: k+d+2\le q\le k+d+j\}$.
Since $P$ is a $j$-vertex path, at least one vertex of $P$ in $X$ is at distance at most $k$ from $D'$, implying that $\dist_{G'}(V(P), D')\leq k$, a contradiction.
We conclude that $D'$ is a distance\=/$k$ $P_j$\=/dominating vertex set in $G'$ such that $|D'|=|D|+1$.
We conclude that $\gamma_k^{1,j}(G') \leq \gamma_k^{1,j}(G)+1$.

For the converse inequality, let $D'$ be a distance\=/$k$ $P_j$\=/dominating vertex set in $G'$ with size $\gamma_k^{1,j}(G')$ that minimizes $|D'\cap X|$.
First, we claim that $D'$ contains exactly one vertex from $X$.
Let $P$ be the subpath of $R$ with endpoints $x_{k+1}$ and $x_{k+j}$.
Since $\dist_{G'}(x_{k+1},V(G')\setminus X)>k$ and $\dist_{G'}(x_{k+j},V(G')\setminus X)>k$, we have $\dist_{G'}(V(P),V(G')\setminus X)>k$.
Hence, $D'$ must contain at least one vertex from $X$.
Suppose that $|D'\cap X|\ge 2$ and let $D^*=(D'\setminus X)\cup \{v, x_1\}$.
Note that since $j \leq 2$, for every $j$-vertex path $P$ in $G'$ it holds either $V(P) \subseteq X \cup \{u,v\}$ or $V(P) \subseteq V(G)$.
Observe that $D^*\subseteq V(G')$, $|D^*| \leq |D'|$, and every $j$-vertex path $P$ with $V(P)\subseteq X\cup\{u,v\}$ is at distance at most $k$ from $v$ or $x_1$.
Furthermore, for every $j$-vertex path $P$ of $G'$ with $V(P)\subseteq V(G')\setminus X$, and consequently $V(P)\subseteq V(G)$, we have that $\dist_{G'}(V(P), D^*)\le \dist_{G'}(V(P), D')\le k$.
Hence, $D^*$ is a distance\=/$k$ $P_j$\=/dominating vertex set in $G'$ with size at most $|D'|$.
However, $|D^*\cap X|=1<2\le |D'\cap X|$, a contradiction with the definition of $D'$.
So we have that $|D'\cap X|=1$.
Thus, there exists a unique $i\in \{1,\dots, 2k+j\}$ such that $x_i\in D'$.
We assume without loss of generality that $i\le k+1$ (the other case is symmetric).
Let $D=D'\setminus \{x_i\}$ and note that $D\subseteq V(G)$. 
We first show that $\dist_G(v, D)\le i-1$.
Note that $\dist_{G'}(x_{i+k+1},x_i)>k$.
Let $\hat{P}$ be the subpath of $R$ with endpoints $x_{i+k+1}$ and $x_{i+k+j}$, where $x_{2k+j+1}=v$.
Then $\dist_{G'}(V(\hat{P}),x_i)>k$.
So there exists a vertex $\hat{w}\in D'\setminus\{x_i\}= D$ such that $\dist_{G'}(V(\hat{P}),\hat{w})\le k$.
Since $\dist_{G'}(V(\hat P),v)=k+1-i$ and every path of length at most $k$ from $V(\hat P)$ to $\hat w$ exits $X$ through $v$, we obtain $\dist_G(v,D)\le\dist_G(v,\hat w)\le\dist_{G'}(v,\hat w)=\dist_{G'}(V(\hat P),\hat w)-(k+1-i)\le i-1$.
We conclude the proof by showing that $D$ is a distance\=/$k$ $P_j$\=/dominating vertex set in~$G$.
Suppose for a contradiction that this is not the case.
Then there exists a $j$-vertex path $P$ in $G$ such that $\dist_G(V(P), D)>k$.
Note that if $v\in V(P)$, then $\dist_G(V(P), D)\le \dist_G(v, D)\le i-1\le k$, a contradiction.
We obtain that $v$ is not a vertex of $P$; in particular, $P$ is a path in $G'$.
This implies that $\dist_{G'}(V(P), D'\setminus\{x_i\})>k$, and since $D'$ is a distance\=/$k$ $P_j$\=/dominating vertex set in $G'$, we must have $\dist_{G'}(V(P), x_i)\le k$.
Let $Q$ be a shortest path between $V(P)$ and $x_i$, and notice that $Q$ contains $u$ or $v$.
Since $i\le k+1$, the subpath of $R$ with endpoints $x_{i}$ and $v$ has length $2k+j+1-i\ge k+1$. 
Consequently, the last vertex of $V(G)$ on $Q$ is $u$.
This implies that $\dist_{G'}(V(P), x_i)=\dist_{G'}(V(P),u)+i\le k$.
Consequently, $\dist_G(V(P), u)\le \dist_{G'}(V(P), u)\le k-i$.
It follows that $\dist_G(V(P), D)\le \dist_G(V(P), u)+\dist_G(u,v)+\dist_G(v, D)\le (k-i)+1+(i-1)=k$, a contradiction with the assumption that $\dist_G(V(P), D)>k$.
Thus, $D$ is a distance\=/$k$ $P_j$-dominating vertex set in $G$ with size $|D|=|D'|-1$.
We conclude that $\gamma_k^{1,j}(G) +1 \leq \gamma_k^{1,j}(G')$.
\end{proof}

\begin{corollary}\label{Poljak for i=1 corollary}
Fix three integers $j\in \{1,2\}$ and $k,p\ge 0$.
Let $G$ be a graph, $e\in E(G)$, and $G'$ be the graph obtained from $G$ by subdividing the edge $e$ exactly $p(2k+j)$ times.
Then 
$\gamma_k^{1,j}(G')= \gamma_k^{1,j}(G)+p$.
\end{corollary}

\begin{proof}
Fix $j\in\{1,2\}$ and $k\ge 0$.
We use induction on $p$.
For $p=0$ the statement is trivial, and for $p=1$ this follows from \cref{Poljak for i=1} .
Now let $p>1$, let $G'$ be as in the claim, and let $G''$ be the graph obtained from $G$ by subdividing the edge $e$ exactly $(p-1)(2k+j)$ times.
Denoting by $P$ the path replacing $e$ in $G''$, observe that $G'$ can be obtained from $G''$ by subdividing one of the edges of $P$ exactly $2k+j$ times.
By the induction hypothesis, we have $\gamma_k^{1,j}(G'')=\gamma_k^{1,j}(G)+p-1$ .
\Cref{Poljak for i=1} implies that $\gamma_k^{1,j}(G')=\gamma_k^{1,j}(G'')+1$.
Hence, we infer that $\gamma_k^{1,j}(G')=\gamma_k^{1,j}(G)+p,$ as claimed.
\end{proof}

\begin{theorem}\label{NP-hardness cycle i=1}
Let $H$ be a graph containing a cycle.
Then for every fixed integer $k\ge 1$, {\DVDS} and {\DVC} are \NP-complete on $H$-free graphs.
\end{theorem}

\begin{proof}
Let $G$ be any graph, and $k\geq 1$ and $j \in \{1,2\}$ two integers.
Denote by $g$ the girth of $H$ and let $G'$ be the graph obtained from $G$ by subdividing every edge of $G$ exactly $g(2k+j)$ times.
Note that $G'$ is obtained in polynomial time.
By \cref{Poljak for i=1 corollary}, we have $\gamma_k^{1,j}(G')=\gamma_k^{1,j}(G)+g|E(G)|$.
Together with \cref{observation j = 1 and j = 2}, we obtain $\gamma_k(G')=\gamma_k(G)+g|E(G)|$ and $\tau_k(G')=\tau_k(G)+g|E(G)|$.
Moreover, observe that $G'$ has no cycle of length $g$, and thus is $H$-free.
According to \cref{DVC and DVDS NP-complete claw-free}, {\DVDS} and {\DVC} are \NP-complete, and thus we readily conclude that {\DVDS} and {\DVC} remain \NP-complete on $H$-free graphs whenever $H$ contains a cycle.
\end{proof}

\subsubsection*{Dominating with edges}

\begin{lemma}\label{Poljak for i=2}
Fix two integers $j\in \{1,2\}$ and $k\ge 0$.
Let $G$ be a graph without isolated vertices, $e \in E(G)$, and $G'$ be the graph obtained from $G$ by subdividing the edge $e$ exactly $2k+j+1$ times. Then
$\gamma_k^{2,j}(G') = \gamma_k^{2,j}(G)+1$.
\end{lemma}

\begin{proof}
We use similar notation as in the proof of \Cref{Poljak for i=1}: let $u$ and $v$ be the endpoints of $e$, let $R$ be the path between $u$ and $v$ in $G'$ obtained from the subdivision of the edge $e=\{u,v\}$ in~$G$, and let $X = \{x_1, \dots, x_{2k+j+1}\}$ be the set of internal vertices of $R$, with $u$ adjacent to $x_1$, vertex $x_i$ adjacent to $x_{i+1}$ for every $i\in \{1,\dots, 2k+j\}$, and vertex $x_{2k+j+1}$ adjacent to $v$.

Let $F\subseteq E(G)$ be a minimum distance\=/$k$ $P_j$\=/dominating edge set in $G$ (for $j = 1$, the existence of $F$ follows from the assumption that $G$ does not have isolated vertices).
We assume that $\dist_G(u,F) \geq \dist_G(v,F)$, since otherwise we can relabel $u$, $v$, and the vertices $x_i$, for $i \in \{1,\dots,2k+j+1\}$, accordingly.
We consider two cases based on whether the edge $e$ belongs to $F$ or not.

Assume first that $e\in F$.
Define $F'=(F\setminus \{e\})\cup\{\{u, x_1\}, \{v, x_{2k+j+1}\}\}$.
Clearly, $F'\subseteq E(G')$.
Observe that for every $j$-vertex path $P$ in $G$, we have $\dist_G(V(P), F\setminus\{e\})\le k$ or $\dist_G(V(P), e)\le k$.
We claim that $F'$ is a distance\=/$k$ $P_j$\=/dominating edge set in $G'$.
Suppose there exists a $j$-vertex path $P$ in $G'$ such that $\dist_{G'}(V(P), F')>k$.
Note that either $V(P) \subseteq V(G)$ or $V(P) \cap X \ne \emptyset$.
Consider first the case when $V(P)\subseteq V(G)$.
Let $Q$ be a shortest path in $G$ from $V(P)$ to an endpoint of an edge of $F$. 
Its length is at most $k$. 
Since both endpoints of $e$ are already endpoints of edges in $F$, $Q$ does not contain $e$.
Thus $Q$ remains a path in $G'$, and its last vertex is incident with an edge of $F'$. 
It follows that $\dist_{G'}(V(P),F')\le |E(Q)|\le k$, a contradiction.
Now consider the case when $V(P)\cap X \ne \emptyset$.
Since $\dist_{G'}(\{u, x_1\}, x_i)\le k$ for all $i$ such that $1\le i \le k+1$ and $\dist_{G'}(\{v, x_{2k+j+1}\}, x_i)\le k$ for all $i$ such that $k+j+1 \le i \le 2k+j+1$, exactly $j-1$ vertices in $X\cup\{u,v\}$ are not within distance $k$ from $\{u,x_1\}$ or $\{v,x_{2k+j+1}\}$.
Hence, as both $\{u,x_1\}$ and $\{v,x_{2k+j+1}\}$ belong to $F'$, we have that $P$ is at distance at most $k$ from $\{u, x_1\}, \{x_{2k+j+1}, v\}$ and thus from $F'$ as well, contradicting the assumption.
Therefore, whenever $e \in F$ we have that $F'$ is a distance\=/$k$ $P_j$\=/dominating edge set in $G'$ with size $|F'| = |F|+1$.

Now assume that $e \notin F$.
Let $d = \dist_G(v, F)$.
Recall that we assumed that $\dist_G(u,F) \geq \dist_G(v,F)$, and, hence, $d =\dist_G(\{u,v\},F)\le k$.
Let $F'= F\cup \{\{x_{d+1}, x_{d+2}\}\}$.
Note that $F'\subseteq E(G')$.
We claim that $F'$ is a distance\=/$k$ $P_j$\=/dominating edge set in $G'$.
Suppose that there exists a $j$-vertex path $P$ in $G'$ such that $\dist_{G'}(V(P),F') > k$.
We consider two cases depending on whether $V(P) \subseteq V(G)$ or not.
Consider first the case when $V(P) \subseteq V(G)$.
Let $Q$ be a shortest path in $G$ from $P$ to $F$. 
Then $Q$ has length at most $k$, and the assumption that $V(P) \subseteq V(G)$ implies that $Q$ contains the edge $\{u,v\}$, for otherwise we would have $\dist_{G'}(V(P),F') \le |E(Q)| \leq k$.
Therefore, $\dist_G(u,F) = \dist_G(v,F)+1$ (as we assumed that $\dist_G(u,F) \geq \dist_G(v,F)$), which in turn implies that $\dist_G(V(P),v) = \dist_G(V(P),u)+1$.
Thus, $\dist_G(V(P),v) \leq k - d$ and $\dist_G(V(P),u)\leq k-d-1$.
However, $\dist_{G'}(u,x_{d+1})=d+1$, and we get that 
\[\begin{array}{rcll}
   \dist_{G'}(V(P), F')& \leq &\dist_{G'}(V(P), \{x_{d+1}, x_{d+2}\}) =  \dist_{G'}(V(P), u)+\dist_{G'}(u, \{x_{d+1}, x_{d+2}\})\\
& \leq & (k-d-1)+(d+1) = k\,,
\end{array}\]
a contradiction.
Now, assume that $V(P) \nsubseteq V(G)$.
Then, $P$ contains a vertex $x_i \in X$.
Observe that if $i\ge k+d+j+2$, then $\dist_{G'}(x_i,v) \leq k-d$, and, hence, $\dist_{G'}(x_i, F') \leq \dist_{G'}(x_i, F) \leq \dist_{G'}(x_i,v) + \dist_{G'}(v,F) = \dist_{G'}(x_i,v) + \dist_{G}(v,F) \leq (k - d) + d = k$.
Furthermore, if $i\le d+1$, then $\dist_{G'}(x_i, x_{d+1})\le d \le k$, and if $d+2\le i\le k+d+2$, then $\dist_{G'}(x_i, x_{d+2})\le k$.
Thus, there are only $j-1$ vertices in $X$ that are at distance more than $k$ from $F'$, namely vertices in the set $\{x_q: k+d+3\le q\le k+d+j+1\}$.
Since $P$ is a $j$-vertex path, at least one vertex of $P$ in $X$ is at distance at most $k$ from $F'$, implying that $\dist_{G'}(V(P), F')\leq k$, a contradiction.
We conclude that $F'$ is a distance\=/$k$ $P_j$\=/dominating edge set in $G'$ with size $|F'|=|F|+1$.

In both cases, we get that $|F'| = |F|+1$.
Since $|F| = \gamma_k^{2,j}(G)$, we have $\gamma_k^{2,j}(G') \le \gamma_k^{2,j}(G)+1$.

For the converse direction, let $F'$ be a distance\=/$k$ $P_j$\=/dominating edge set in $G'$ with size $\gamma_k^{2,j}(G')$.
The $j$-vertex subpath of $R$ with endpoints $x_{k+1}$ and $x_{k+j}$ is at distance greater than $k$ from $V(G)$.
Hence, $F'$ contains at least one edge of $E(G')\setminus E(G)$.
We consider separately the cases when $|F'\cap (E(G')\setminus E(G))|  = 1$ and when ${|F'\cap (E(G')\setminus E(G))|\ge 2}$.
Assume first that $|F'\cap (E(G')\setminus E(G))|=1$.
Writing $x_0 = u$ and $x_{2k+j+2} = v$, we have $F'\cap (E(G')\setminus E(G))=\{\{x_i, x_{i+1}\}\}$ for some $i\in \{0,1,\ldots, 2k+j+1\}$.
Without loss of generality, we assume that $i\le \lfloor\frac{2k+j+1}{2}\rfloor = k+1$ (the other case is symmetric).
Let $F=F'\setminus \{\{x_i, x_{i+1}\}\}$.
Then $F\subseteq E(G)$.
We claim that $F$ is a distance\=/$k$ $P_j$\=/dominating edge set in~$G$.
Suppose for a contradiction that there exists a $j$-vertex path $P$ in $G$ such that $\dist_G(V(P), F)>k$.
If $j=2$ and $P$ is the edge $e$, then $\dist_G(V(P),F)=\dist_G(e,F)\le\dist_{G'}(v,F)\le k$: indeed, the $j$-vertex subpath of $R$ with endpoints $x_{2k+3}$ and $x_{2k+j+2}$ must be dominated by $F$ via $v$, since it is at distance in $R$ more than $k$ from $\{x_i,x_{i+1}\}$. 
This contradicts the choice of $P$. 
Hence, $P$ is also a $j$-vertex path in $G'$.
Therefore, since $F'$ is a distance\=/$k$ $P_j$\=/dominating edge set in $G'$, there exists an edge $f'\in F'$ such that $\dist_{G'}(V(P), f')\le k$.
If $f'\neq \{x_i, x_{i+1}\}$, then $f'\in E(G)$ and thus $\dist_G(V(P), F)\le \dist_G(V(P), f')\le \dist_{G'}(V(P), f')\le k$, which contradicts the assumption that $\dist_G(V(P), F)>k$.
It follows that $f'=\{x_i, x_{i+1}\}$.
The $j$-vertex subpath $Q$ of $R$ with endpoints $x_{i+k+2}$ and $x_{i+k+j+1}$ is at distance more than $k$ from $f'$,
so there exists an edge $f''\in F'\setminus \{\{x_i, x_{i+1}\}\}=F$ such that $\dist_{G'}(Q, f'')\le k$.
Any path of length at most $k$ from $Q$ to an endpoint of $f''$ must leave $R$ through~$v$. 
Since $\dist_{G'}(Q,v)=k-i+1$, we have $\dist_{G'}(f'',v)\le i-1$.
Moreover, since $f''\in E(G)$, we have that $\dist_G(f'', v)\le i-1$. 
The subpath of $R$ from $v$ to $f'$ has length $2k+j-i+1\ge k+1$. 
Thus any path of length at most $k$ in $G'$ from $V(P)$ to $f'$ must enter $R$ through $u$. 
Therefore,
\begin{flalign*}
\dist_{G}(V(P), F) &\le  \dist_{G}(V(P), u)+\dist_{G}(u,v)+\dist_G(v, f'') \\
& \le  (\dist_{G'}(V(P), f')-\dist_{G'}(f', u)) + 1 + (i-1)\\
&\le  (k-i)+1+(i-1)=k\,,
\end{flalign*}
which contradicts the assumption that $\dist_G(V(P), F)>k$.
Hence, $F$ is a distance\=/$k$ $P_j$\=/dominating edge set in $G$ with size $|F|=|F'|-1$ when $|F'\cap(E(G')\setminus E(G))|=1$.

Assume now that $|F'\cap (E(G')\setminus E(G))|\ge 2$.
In this case we define $F=(F'\cap E(G))\cup\{e\}$.
Note that $F\subseteq E(G)$ and $|F|\le |F'|-1$.
We claim that $F$ is a distance\=/$k$ $P_j$\=/dominating edge set in~$G$.
Suppose for a contradiction that there exists a $j$-vertex path $P$ in $G$ such that $\dist_G(V(P), F)>k$.
As $\dist_G(V(P), F)>0$ and $e\in F$, we have that $V(P)\cap e=\emptyset$, hence, $P$ belongs to $G'$ and because $F'$ is a distance\=/$k$ $P_j$\=/dominating edge set in $G'$, we have that $\dist_{G'}(V(P), f')\le k$ for some $f'\in F'$.
If $f'\in E(G)$, then $f'\in F$ and $\dist_G(V(P), F)\le \dist_G(V(P), f')\le \dist_{G'}(V(P), f')\le k$, which contradicts the assumption $\dist_G(V(P), F)>k$.
If $f'\in E(G')\setminus E(G)$, then 
\begin{align*} 
\dist_G(V(P), F)&\le \dist_G(V(P), e) = \min\{\dist_{G}(V(P), u), \dist_{G}(V(P), v)\}\\
&=\min\{\dist_{G'}(V(P), u), \dist_{G'}(V(P), v)\}\le \dist_{G'}(V(P), f')\le k\,,
\end{align*}
a contradiction.
Therefore, $F$ is a distance\=/$k$ $P_j$\=/dominating edge set in $G$ with size $|F|\le |F'|-1$, implying that $\gamma_k^{2,j}(G) \le \gamma_k^{2,j}(G')-1$.
\end{proof}

We derive the following corollary (the proof is similar to the one of \cref{Poljak for i=1 corollary}).

\begin{corollary}\label{Poljak for i=2 corollary}
Fix three integers $j\in \{1,2\}$ and $k,p\ge 0$.
Let $G$ be a graph without isolated vertices, $e\in E(G)$, and $G'$ be the graph obtained from $G$ by subdividing the edge $e$ exactly $p(2k+j+1)$ times.
Then $\gamma_k^{2,j}(G') = \gamma_k^{2,j}(G)+p$.
\end{corollary}

A similar proof as for \cref{NP-hardness cycle i=1} gives the following theorem.

\begin{theorem}\label{NP-hardness cycle i=2}
Let $H$ be a graph containing a cycle.
Then for every fixed integer $k\ge 1$, {\DEC} and {\DEDS} are \NP-complete on $H$-free graphs.
\end{theorem}

\subsection{When \texorpdfstring{$H$}{H} is a linear forest}\label{subsec:linear forest}

In the previous two subsections, we showed \NP-completeness results on $H$-free graphs whenever $H$ contains a cycle or an induced claw.
It remains to consider what happens when $H$ is a linear forest (i.e., a disjoint union of paths).
We show \NP-completeness results only for certain linear forests $H$, which, nonetheless, correspond to the only minimal \NP-complete cases arising from linear forests unless $\P = \NP$ (as follows from our dichotomy results in \cref{sec:dichotomies}).

This time we adopt a different approach than in the previous two subsections and provide two constructions to show the \NP-completeness of the four distance problems, depending on whether vertices or edges have to be dominated (at distance).
In both cases, we reduce from the \textsc{Vertex Cover} problem.

\subsubsection*{Dominated objects are vertices}

First, we consider the following construction and subsequent lemma that we use later to show the \NP-completeness of {\DVDS} and {\DEC} on $2P_{k+1}$-free chordal graphs.

\begin{construction}\label{construction-paw}
Given a graph $G$ containing at least one edge and an integer $k\ge 1$, we construct a graph $G'$ as follows.
First, we take a complete graph on a set $Q$ of $|V(G)|$ new vertices such that for every vertex $u\in V(G)$ there exists a unique vertex $u'$ in $Q$.
Then, for each edge $\{u,v\}\in E(G)$, we create a $u{,}v$-paw as follows.
We create a path of order $k$ and connect one of its endpoints to both $u'$ and $v'$.
See \cref{fig:paw} for an example.
\begin{figure}[ht]
    \centering
\begin{tikzpicture}[xscale=0.8,yscale=0.6,thick]
\tikzset{every node/.style={draw,circle,fill=black,inner sep=0pt,minimum size=4.5pt}}

\begin{scope}
    \node[label={below left:$u$}] (u) at (0,0){};
    \node[label={below:$v$}] (v) at (1.5,0){};
    \node[label={below right:$w$}] (w) at (3,0){};
    \draw (u) to (v) to (w);
    \node[draw=none ,fill=none, label={$G$}] (G) at (1.5, -2){};
\end{scope}

\draw[thick,->] (4.5,0)--(5.5,0);
\begin{scope}[xshift = 7cm]
    \node[label={below left:$u'$}] (u) at (0,0){};
    \node[label={below:$v'$}] (v) at (1.5,0){};
    \node[label={below right:$w'$}] (w) at (3,0){};
    \draw (u) to (v) to (w);
    \draw (u) to [bend right=65] (w);
    
    \node (uv1) at ($(u)!0.5!(v) + (0,1)$) {};
    \node[draw=none,fill=none,label={$\vdots$}] (t) at ($(uv1) + (0,.5)$) {};
    \node (uv3) at ($(uv1) + (0,2)$) {};
    \node (uv4) at ($(uv1) + (0,3)$) {};
    \draw (u) to (uv1) to (v);
    \draw (uv4) to (uv3);
    \draw (uv1) to ($(uv1) + (0,0.5)$);
    \draw (uv3) to ($(uv3) + (0,-.5)$);
    
    \node (vw1) at ($(v)!0.5!(w) + (0,1)$) {};
    \node[draw=none,fill=none,label={$\vdots$}] (t) at ($(vw1) + (0,.5)$) {};
    \node (vw3) at ($(vw1) + (0,2)$) {};
    \node (vw4) at ($(vw1) + (0,3)$) {};
    \draw (v) to (vw1) to (w);
    \draw (vw4) to (vw3);
    \draw (vw1) to ($(vw1) + (0,0.5)$);
    \draw (vw3) to ($(vw3) + (0,-.5)$);
    
    \draw [decorate,decoration={brace,amplitude=10pt},xshift=5pt,yshift=0pt] (2.25,4) -- (2.25,1) node [draw=none,fill=none,midway,xshift=7pt,label={[align=left]right:{\footnotesize path with\\\footnotesize $k$ vertices}}] {};
    
    \node[draw=none ,fill=none, label={$G'$}] (G') at (1.5, -2){};
    
\end{scope}
\end{tikzpicture}
\caption{A graph $G$ (left) and the graph $G'$ obtained from \cref{construction-paw} given $G$ and $k$ (right).}
    \label{fig:paw}
\end{figure}
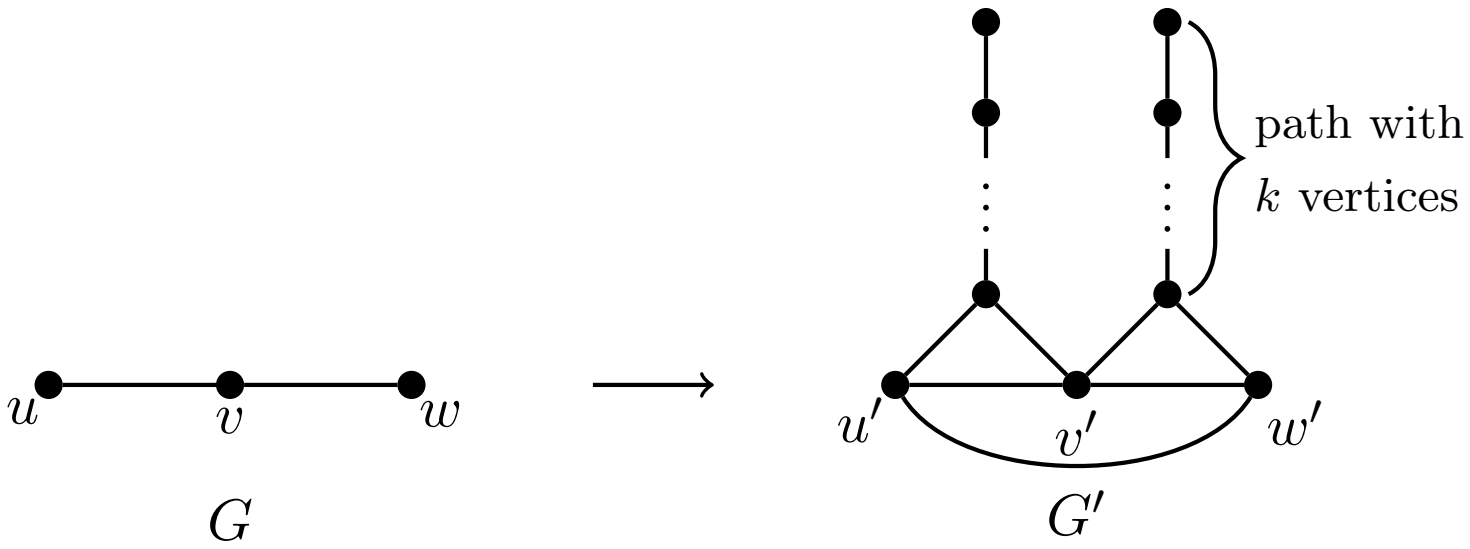
\end{construction}

\begin{lemma}\label{chordal and 2P(k+1)-free}
Let $G$ be a graph 
and $k$ a positive integer.
Let $G'$ be a graph obtained from \cref{construction-paw} given $G$ and~$k$.
Then, $G'$ is chordal and $2P_{k+1}$-free for every $k\ge 1$.
\end{lemma}

\begin{proof}
Notice that any induced subgraph of $G'$ isomorphic to $P_{k+1}$ contains at least one vertex in the clique $Q$, which implies that $G'$ cannot contain $2P_{k+1}$ as an induced subgraph, that is, $G'$ is $2P_{k+1}$-free.
Moreover, $G'$ is chordal by construction since it does not contain an induced cycle of length more than 3.
\end{proof}

In order to prove the \NP-completeness of {\DVDS}, we give the following lemma.

\begin{lemma}\label{chordal domination}
Let $G$ be a graph containing at least one edge 
and $k$ a positive integer.
Let $G'$ be the graph obtained from \cref{construction-paw} given $G$ and~$k$.
Then, $\gamma_k(G')=\tau(G)$.
\end{lemma}

\begin{proof}
Let $C$ be a vertex cover in $G$ with size $\tau(G)$ and $D=\{u':u\in C\}$.
Note that $D\subseteq Q \subseteq V(G');$ we claim that $D$ is a distance\=/$k$ dominating set in $G'$.
Suppose that this is not the case.
Then there exists a vertex $w\in V(G')$ at distance more than $k$ from $D$.
Observe that $D\subseteq Q$, so every vertex in $Q$ is at distance at most 1 from $D$ in $G'$.
Therefore, as $w$ is at distance more than $k$ from $D$, $w\in V(G')\setminus Q$, and, hence, belongs to the $u{,}v$-paw for some edge $\{u,v\}\in E(G)$.
Since $C$ is a vertex cover in $G$, at least one of $u$ or $v$ belongs to $C$.
We assume without loss of generality that $u$ belongs to $C$.
Since $w$ belongs to the $u{,}v$-paw and $u'\in D$, we have $\dist_{G'}(w, D)\le \dist_{G'}(w, u')\le k$, a contradiction.
Thus, $D$ is a distance\=/$k$ dominating set in $G'$ with size $|D|=|C|=\tau(G)$, implying that $\gamma_k(G')\le \tau(G)$.

Let $D$ be a distance\=/$k$ dominating set in $G'$ with size $\gamma_k(G')$.
Observe that if $w\in V(G')\setminus Q$, then $w$ is a vertex in a $u{,}v$-paw for some $\{u,v\}\in E(G)$.
Furthermore, by construction of $G'$, every vertex $x$ of $G'$ with $\dist_{G'}(x, w)\le k$ is such that $\dist_{G'}(x, u')\le k$.
Hence, if $w\in D$, then the set $(D\setminus\{w\})\cup\{u'\}$ is also a distance\=/$k$ dominating set in $G'$ with size $\gamma_k(G')$.
Hence, we may assume that $D\subseteq Q$.
Let $C=\{u\in V(G):u'\in D\}$.
We claim that $C$ is a vertex cover in~$G$.
Suppose not.
Then there is an edge $\{u,v\}\in E(G)$ such that $u,v\not\in C$.
Therefore, $u',v'\not\in D$, but then the vertex $w$ in the $u{,}v$-paw that is at maximum distance from $\{u',v'\}$ is such that $\dist_{G'}(w, D)>\dist_{G'}(w, \{u',v'\})=k$, a contradiction.
Hence, $C$ is a vertex cover in $G$ with size $|C|=|D|=\gamma_k(G')$, implying that $\tau(G)\le \gamma_k(G')$.
\end{proof}

\begin{theorem}\label{DDS hardness on chordal graphs}
For every fixed integer $k\ge 1$, {\DDS} is \NP-complete on $2P_{k+1}$-free chordal graphs.
\end{theorem}
\begin{proof}
Let $G$ be a graph with at least one edge and $k$ a positive integer.
Let $G'$ be the graph obtained from \cref{construction-paw} given $G$ and~$k$.
Note that $G'$ can be obtained in polynomial time.
According to \cref{chordal and 2P(k+1)-free}, $G'$ is $2P_{k+1}$-free and chordal.
Furthermore, \cref{chordal domination} implies that $G$ contains a vertex cover with size at most $\ell$ if and only if $G'$ contains a {\dds} with size at most~$\ell$.
Since \textsc{Vertex Cover} is \NP-complete, as shown by \citeauthor{MR0378476}~\cite{MR0378476}, we conclude that {\DDS} is \NP-complete on $2P_{k+1}$-free chordal graphs for every fixed $k\ge 1$.
\end{proof}

Similarly, to show the \NP-completeness of {\DEC}, we prove the following lemma.

\begin{lemma}\label{chordal edge cover}
Let $G$ be a graph containing at least one edge and $k$ a positive integer.
Let $G'$ be the graph obtained from \cref{construction-paw} given $G$ and~$k$.
Then, $\rho_k(G')=\left\lceil \frac{\tau(G)}{2} \right\rceil$.
\end{lemma}

\begin{proof}
Let $C$ be a vertex cover in $G$ with size $\tau(G)$ and $C'= \{u': u\in C\}$.
Let $M$ be a maximal matching in $G'[C']$.
We now define a set $F\subseteq E(G')$ as follows.
If $|C'|$ is even, then we take $F=M$, and if $|C'|$ is odd, then we take $F=M\cup\{\{u', w'\}\}$ where $u'$ is the unique vertex in $C'$ that is not incident with any edge in $M$ and $w'$ is an arbitrary vertex in $Q\setminus \{u'\}$.
Note that $Q\setminus \{u'\}\not=\emptyset$ as $G$ contains at least one edge.
Furthermore, every vertex in $C'$ is incident with an edge in $F$.
We claim that $F$ is a distance\=/$k$ edge cover in $G'$.
Suppose that this is not the case.
Then there exists a vertex $w\in V(G')$ at distance more than $k$ from $F$.
Observe that $F\not=\emptyset$ as $G$ contains at least one edge.
Moreover, $F\subseteq E(G'[Q])$, and thus, every vertex of $G'$ that is also in $Q$ is at distance at most $1$ from $F$.
Therefore, as $w$ is at distance more than $k$ from $F$, it must be a vertex in $V(G')\setminus Q$, and, hence, belongs to the $u{,}v$-paw for some edge $\{u,v\}\in E(G)$.
Since $C$ is a vertex cover in $G$, at least one of $u$ or $v$ belongs to $C$.
We assume without loss of generality that $u$ belongs to $C$ and thus $u'\in C'$.
Since every vertex of $C'$ is incident with an edge of $F$ and $w$ belongs to the $u{,}v$-paw, we have $\dist_{G'}(w, F)\le \dist_{G'}(w,C') \leq \dist_{G'}(w,u') \leq k$, a contradiction.
Thus, $F$ is a distance\=/$k$ edge cover in $G'$ with size $|F|= \ceil{\frac{|C|}{2}}= \ceil{\frac{\tau(G)}{2}}$, implying that $\rho_k(G')\le \ceil{\frac{\tau(G)}{2}}$.

Let $F$ be a distance\=/$k$ edge cover in $G'$ with size $\rho_k(G')$.
Observe that if $\hat{f}\in E(G')\setminus E(G'[Q])$, then $\hat{f}$ is an edge in the $u{,}v$-paw for some $e=\{u,v\}\in E(G)$.
Observe also that, by construction of $G'$, every vertex $w$ of $G'$ with $\dist_{G'}(w,\hat{f}) \leq k$ is such that $\dist_{G'}(w,\{u',v'\}) \leq k$.
Hence, if $\hat{f}\in F$, then the set $(F\setminus \{\hat{f}\})\cup\{\{u', v'\}\}$ is also a distance\=/$k$ edge cover in $G'$ with size at most $\rho_k(G')$, and therefore with size exactly $\rho_k(G')$.
We may thus assume that $F\subseteq E(G'[Q])$.
Let $C=\{u\in V(G): u'\in f$ for some $f\in F\}$.
We claim that $C$ is a vertex cover in~$G$.
Suppose not.
Then there is an edge $\{u,v\}\in E(G)$ such that $u,v\not\in C$.
Therefore, $\{u',v'\}\not\in F$. 
But then, the vertex $w$ of the $u{,}v$-paw that is at maximal distance from $\{u',v'\}$ is such that $\dist_{G'}(w,F) > \dist_{G'}(w, \{u',v'\}) = k$, a contradiction.
Hence, $C$ is a vertex cover in $G$ with size $|C|\le 2|F|=2\rho_k(G')$, implying that $\tau(G)\le 2\rho_k(G')$, or equivalently, $\frac{\tau(G)}{2}\le \rho_k(G')$.
Since $\rho_k(G')$ is an integer, we obtain $\ceil{\frac{\tau(G)}{2}}\le \rho_k(G')$.
\end{proof}

\begin{theorem}\label{DEC hardness on chordal graphs}
For every fixed integer $k\ge 1$, {\DEC} is \NP-complete on $2P_{k+1}$-free chordal graphs.
\end{theorem}

\begin{proof}
Let $G$ be a graph with at least one edge and $k$ a positive integer.
Let $2G$ be the graph consisting of two disjoint copies of $G$ and let $G'$ be the graph obtained from \cref{construction-paw} given $2G$ and~$k$.
Observe that $G'$ can be obtained in polynomial time and that, according to \cref{chordal and 2P(k+1)-free}, $G'$ is $2P_{k+1}$-free and chordal.
Note also that $\tau(2G)=2\tau(G)$ and, hence, \cref{chordal edge cover} implies that $\rho_k(G')=\ceil{\frac{\tau(2G)}{2}}=\tau(G)$.
Thus, we get that $G$ contains a vertex cover with size at most $\ell$ if and only if $G'$ contains a {\dec} with size at most~$\ell$.
Since \textsc{Vertex Cover} is \NP-complete, we conclude that {\DEC} is \NP-complete on $2P_{k+1}$-free chordal graphs for every fixed $k\ge 1$.
\end{proof}

\subsubsection*{Dominated objects are edges}

Now, we introduce the following construction and lemma that help us establish the \NP-completeness of {\DEDS} and {\DVC} on $\{P_5,2P_3\}$-free chordal graphs if $k=1$ and $2P_{k+1}$-free chordal graphs if $k \geq 2$.

\begin{construction}\label{construction ladder}
Given a graph $G$ containing at least one edge and an integer $k \geq 1$, we construct a graph $G'$ as follows.
First, we take a complete graph on a set $Q$ of $|V(G)|$ new vertices such that for every vertex $u\in V(G)$ there exists a unique vertex $u'$ in $Q$.
Then, for each edge $\{u,v\} \in E(G)$, we create a \emph{$u{,}v$-ladder} as follows.
We create a path $P_{u{,}v}$ of order $k$ and connect one of its endpoints to both $u'$ and $v'$; then 
for each such vertex $w$ of $P_{u{,}v}$ we add a new vertex $w'$ and make it adjacent exactly to the vertices in $N[w]$ (in particular, this means that $N[w'] = N[w]$ in the resulting graph).
We call the unique edge $e$ of the $u{,v}$-ladder such that $\dist_{G'}(e,\{u',v'\})=k$ the \emph{opposite edge} of the edge $\{u',v'\}$.
See \cref{figure ladder} for an example.
\begin{figure}[th]
    \centering
\begin{tikzpicture}[xscale=0.8,yscale=0.6,thick]
\tikzset{every node/.style={draw,circle,fill=black,inner sep=0pt,minimum size=4.5pt}}
\begin{scope}
    \node[label={below left:$u$}] (u) at (0,0){};
    \node[label={below right:$v$}] (v) at (2,0){};
    \node[label={below right:$w$}] (ww) at (4,0){};
    \draw (u) to (v) to (ww);
    \node[draw=none ,fill=none, label={$G$}] (G) at (2, -2){};
\end{scope}
\draw[thick,->] (5,0)--(6,0);
\begin{scope}[xshift = 7cm]
    \node[label={below left:$v'$}] (u0) at (2,0) {};
    \node[label={below right:$w'$}] (v0) at (4,0) {};
    \node[label={below right:$u'$}] (w0) at (0,0) {};
    \draw[] (w0) to (u0);
    \node[] (ur) at (2.5,4) {}; \node[] (vr) at (3.5,4) {}; \node[] (urr) at (2.5,3) {}; \node[] (vrr) at (3.5,3) {};
    \node[] (u1) at (2.5,1) {}; \node[] (v1) at (3.5,1) {};
    \draw (u0) to (v0); \draw (ur) to node [draw=none,fill=none,above=-18pt]{\footnotesize opposite edge} (vr);
    \draw (u0) to (u1); \draw (v0) to (v1); \draw (u0) to (v1); \draw (v0) to (u1); \draw (u1) to (v1);
    \draw (ur) to (urr); \draw (vr) to (vrr);
    \draw (ur) to (vrr); \draw (vr) to (urr);
    \draw (urr) to (vrr); \draw [decorate,decoration={brace,amplitude=10pt},xshift=5pt,yshift=0pt] (3.5,4) -- (3.5,1) node [draw=none,fill=none,midway,xshift=7pt,label={[align=left]right:{\footnotesize path with\\\footnotesize $k$ vertices}}] {};
    \draw (2.5,1) to (2.5,1.5); \draw (2.5,3) to (2.5,2.5);
    \node [draw=none,fill=none,label={$\vdots$}] at (2.5,1.5){};
    \draw (3.5,1) to (3.5,1.5); \draw (3.5,3) to (3.5,2.5);
    \node[draw=none,fill=none,label={$\vdots$}] (t) at (3.5,1.5){};

    \node[] (wr) at (0.5,4) {}; \node[] (uur) at (1.5,4) {}; \node[] (wrr) at (0.5,3) {}; \node[] (uurr) at (1.5,3) {};
    \node[] (w1) at (0.5,1) {}; \node[] (uu1) at (1.5,1) {};
    \draw (w0) to (u0); \draw (wr) to (uur);
    \draw (w0) to (w1); \draw (u0) to (uu1); \draw (w0) to (uu1); \draw (u0) to (w1); \draw (w1) to (uu1);
    \draw (wr) to (wrr); \draw (uur) to (uurr);
    \draw (wr) to (uurr); \draw (uur) to (wrr);
    \draw (0.5,1) to (0.5,1.5); \draw (0.5,3) to (0.5,2.5);
    \node [draw=none,fill=none,label={$\vdots$}] at (0.5,1.5){};
    \draw (1.5,1) to (1.5,1.5); \draw (1.5,3) to (1.5,2.5);
    \node[draw=none,fill=none,label={$\vdots$}] (t) at (1.5,1.5){};
    \draw (wrr) to (uurr);
    
    \node[draw=none ,fill=none, label={$G'$}] (G') at (2, -2){};
\end{scope}
\end{tikzpicture}
\caption{A graph $G$ (left) and the graph $G'$ obtained from \cref{construction ladder} given $G$ and $k$ (right).}
\label{figure ladder}
\end{figure}
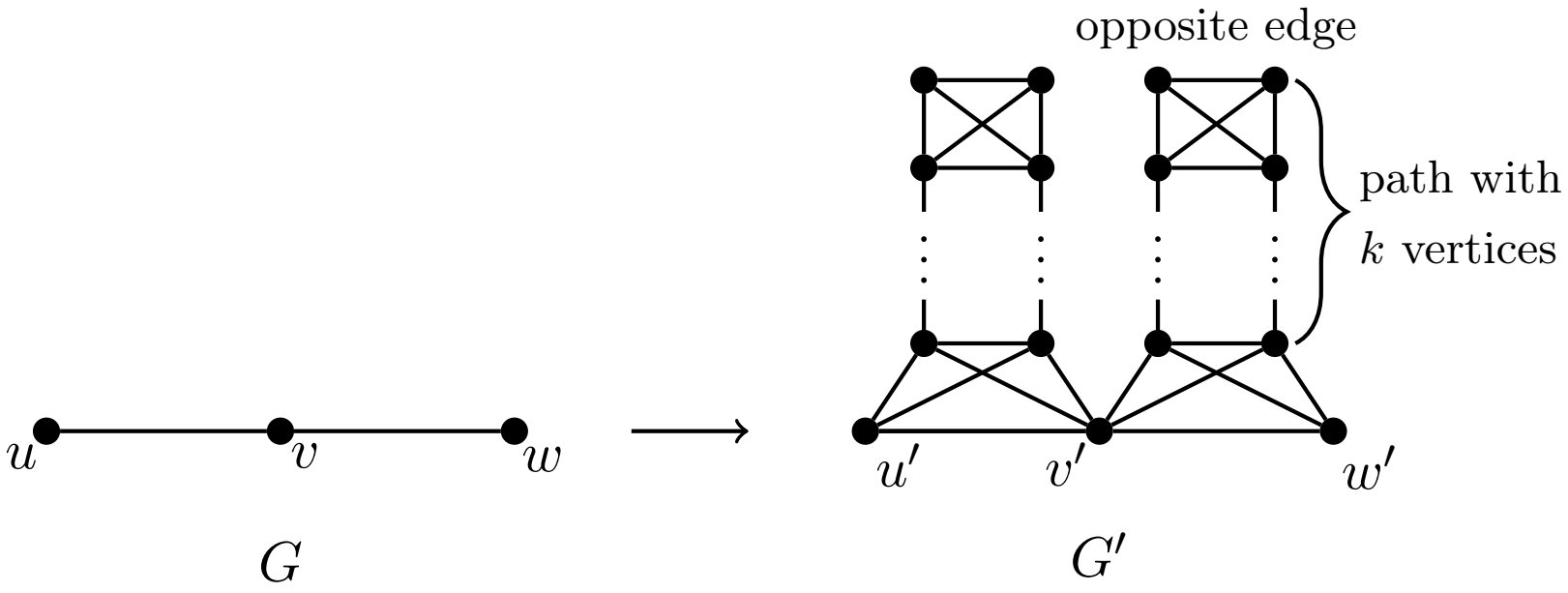
\end{construction}

\begin{lemma}\label{chordal and ladder 2P(k+1)-free}
Let $G$ be a graph 
and $k$ a positive integer.
Let $G'$ be the graph obtained from \cref{construction ladder} given $G$ and~$k$.
If $k=1$, then $G'$ is $\{P_5, 2P_3\}$-free and if $k\ge 2$, then $G'$ is $2P_{k+1}$-free.
Moreover, $G'$ is chordal for every $k\ge 1$.
\end{lemma}

\begin{proof}
Notice that any induced subgraph of $G'$ isomorphic to $P_{\max\{k+1,3\}}$ contains at least one vertex in the clique $Q$, which implies that $G'$ cannot contain $2P_{\max\{k+1,3\}}$ as an induced subgraph, that is, if $k = 1$, then $G'$ is $2P_3$-free, and if $k\ge 2$, then $G'$ is $2P_{k+1}$-free.
Furthermore, if $k=1$, then $G'$ is also $P_5$-free.
To see this, consider an induced path $P$ in $G'$ of order $4$.
Then $P$ has both its endpoints in $V(G') \setminus Q$ and its two internal vertices in $Q$, as otherwise $P$ would not be induced.
This readily implies that $P$ is a maximal induced path, and thus that $G'$ is $P_5$-free.
Moreover, $G'$ is chordal by construction since there is no induced cycle of length more than $3$.
\end{proof}

The main ingredient of the proof of \cref{NP-complete DEDS 2Pk+1 chordal} is the following lemma.

\begin{lemma}\label{chordal edge domination}
Let $G$ be a graph containing at least one edge and $k$ a positive integer.
Let $G'$ be the graph obtained from \cref{construction ladder} given $G$ and~$k$.
Then, $\gamma'_k(G')=\ceil{\frac{\tau(G)}{2}}$.
\end{lemma}

\begin{proof}
Let $C$ be a vertex cover in $G$ with size $\tau(G)$ and $C'= \{u': u\in C\}$.
Let $M$ be a maximal matching in $G'[C']$.
We define a set $F\subseteq E(G')$ as follows.
If $|C'|$ is even, then we take $F=M$, 
and if $|C'|$ is odd, then we take $F=M\cup\{\{u', w'\}\}$ where $u'$ is the unique vertex in $C'$ that is not incident with any edge in $M$ and $w'\in Q\setminus\{u'\}$.
Note that $Q\setminus \{u'\}\not=\emptyset$ as $G$ contains at least one edge.
Furthermore, every vertex in $C'$ is incident with an edge in $F$.
We claim that $F$ is a distance\=/$k$ edge dominating set in $G'$.
Suppose that this is not the case.
Then there exists an edge $f\in E(G')$ at distance more than $k$ from $F$.
Observe that $F\not=\emptyset$ as $G$ contains at least one edge.
Moreover, $F\subseteq E(G'[Q])$, and thus, every edge of $G'$ having an endpoint in $Q$ is at distance at most $1$ from $F$.
Therefore, as $f$ is at distance more than $k$ from $F$, it must have both endpoints in $V(G')\setminus Q$, and, hence, belongs to the $u{,}v$-ladder for some edge $\{u,v\}\in E(G)$.
Since $C$ is a vertex cover in $G$, at least one of $u$ or $v$ belongs to $C$.
We assume without loss of generality that $u$ belongs to $C$.
Since $f$ belongs to the $u{,}v$-ladder, $u' \in C'$, and $u'$ is incident with an edge of $F$, we have $\dist_{G'}(f, F)\le \dist_{G'}(f,C') \leq \dist_{G'}(f,u') \leq k$, a contradiction.
Thus, $F$ is a distance\=/$k$ edge dominating set in $G'$ with size $|F|= \ceil{\frac{|C|}{2}}= \ceil{\frac{\tau(G)}{2}} $, implying that $\gamma'_k(G')\le \ceil{\frac{\tau(G)}{2}}$.

For the converse inequality, let $F$ be a distance\=/$k$ edge dominating set in $G'$ with size $\gamma'_k(G')$.
Observe that if $\hat{f}\in E(G')\setminus E(G'[Q])$, then $\hat{f}$ is an edge in a $u{,}v$-ladder for some $e=\{u,v\}\in E(G)$.
Observe also that, by construction of $G'$,
every edge $f$ of $G'$ with $\dist_{G'}(f,\hat{f}) \leq k$ is such that $\dist_{G'}(f,\{u',v'\}) \leq k$.
Hence, if $\hat{f}\in F$, then the set $(F\setminus \{\hat{f}\})\cup\{\{u', v'\}\}$ is also a distance\=/$k$ edge dominating set in $G'$ with size at most $\gamma'_k(G')$, therefore, with size $\gamma'_k(G')$.
Thus, we may assume that $F\subseteq E(G'[Q])$.
Let $C=\{u\in V(G): u'\in f$ for some $ f\in F\}$.
We claim that $C$ is a vertex cover in~$G$.
Suppose, for a contradiction, that $C$ is not a vertex cover in~$G$.
Then there is an edge $\{u,v\}\in E(G)$ such that $u,v\not\in C$.
Therefore, $\{u',v'\}\not\in F$, but then the opposite edge $\hat{e}$ of the edge $\{u', v'\}$ is such that $\dist_{G'}(\hat{e},F) > \dist_{G'}(\hat e, \{u',v'\}) = k$, a contradiction.
Hence, $C$ is a vertex cover in $G$ with size $|C|\le 2|F|=2\gamma'_k(G')$, implying that $\tau(G)\le 2\gamma'_k(G')$, or equivalently, $\frac{\tau(G)}{2}\le \gamma'_k(G')$.
Since $\gamma'_k(G')$ is an integer, we obtain $\ceil{\frac{\tau(G)}{2}}\le \gamma'_k(G')$.
\end{proof}

\begin{theorem}\label{NP-complete DEDS 2Pk+1 chordal}
\DEDS[1] is \NP-complete on $\{P_5,2P_3\}$-free chordal graphs, and for all $k\ge 2$, \DEDS[k] is \NP-complete on $2P_{k+1}$-free chordal graphs.
\end{theorem}

\begin{proof}
The problem is in \NP.
To prove \NP-hardness, we again reduce from \textsc{Vertex Cover}.
Consider an input to the \textsc{Vertex Cover} problem consisting of a graph $G$ containing at least one edge and an integer~$\ell$.
Let $2G$ be the graph consisting of two disjoint copies of $G$ and let $G'$ be the graph obtained from \cref{construction ladder} given $2G$ and~$k$.
Note that $\tau(2G)=2\tau(G)$ and, hence, $\gamma'_k(G')=\ceil{\frac{\tau(2G)}{2}}=\tau(G)$.
By \cref{chordal edge domination}, we infer that $G$ contains a vertex cover with size at most $\ell$ if and only if $G'$ contains a distance\=/$k$ edge dominating set with size at most~$\ell$. 
The claimed \NP-hardness follows.
\end{proof}

Lastly, before proving \cref{NP-complete DVC 2Pk+1 chordal}, we need the following lemma.

\begin{lemma}\label{chordal vertex cover}
Let $G$ be a graph containing at least one edge and $k\ge 1$ an integer.
Let $G'$ be the graph obtained from \cref{construction ladder} given $G$ and~$k$.
Then, $\tau_k(G')=\tau(G)$.
\end{lemma}

\begin{proof}
Let $C$ be a vertex cover in $G$ with size $\tau(G)$ and $C'= \{u': u\in C\}$.
Note that $C'\subseteq Q\subseteq V(G')$; we claim that $C'$ is a distance\=/$k$ vertex cover in $G'$.
Suppose that this is not the case.
Then there exists an edge $f\in E(G')$ at distance more than $k$ from $C'$.
Observe that $C'\subseteq Q$, and thus, every edge of $G'$ having one endpoint in $Q$ is at distance at most $1$ from $C'$.
Therefore, as $f$ is at distance more than $k$ from $C'$, it must have both endpoints in $V(G')\setminus Q$, and, hence, belongs to the $u{,}v$-ladder for some edge $\{u,v\}\in E(G)$.
Since $C$ is a vertex cover in $G$, at least one of $u$ or $v$ belongs to $C$.
We assume without loss of generality that $u$ belongs to $C$.
Since $f$ belongs to the $u{,}v$-ladder and $u' \in C'$, we have $\dist_{G'}(f,C') \leq \dist_{G'}(f,u') \leq k$, a contradiction.
Thus, $C'$ is a distance\=/$k$ vertex cover in $G'$ with size $|C'|=|C|= \tau(G)$, implying that $\tau_k(G')\le \tau(G)$.

Let $C'$ be a distance\=/$k$ vertex cover in $G'$ with size $\tau_k(G')$.
Observe that if $w\in V(G')\setminus Q$, then $w$ is a vertex in the $u{,}v$-ladder for some $\{u,v\}\in E(G)$.
Observe also that, by construction of $G'$,
every edge $f$ of $G'$ with $\dist_{G'}(f,w) \leq k$ is such that $\dist_{G'}(f,u') \leq k$.
Hence, if $w\in C'$, then the set $(C'\setminus \{w\})\cup\{u'\}$ is also a distance\=/$k$ vertex cover in $G'$ with size $\tau_k(G')$.
Hence, we may assume that $C'\subseteq Q$.
Let $C=\{u\in V(G): u'\in C'\}$.
Suppose that $C$ is not a vertex cover in~$G$.
Then there is an edge $\{u,v\}\in E(G)$ such that $u,v\not\in C$.
Therefore, $u',v'\not\in C'$, but then the opposite edge $e$ of the edge $\{u',v'\}$ is such that $\dist_{G'}(e,C') > \dist_{G'}(e, \{u',v'\}) = k$, a contradiction.
Hence, $C$ is a vertex cover in $G$ with size $|C|=|C'|=\tau_k(G')$, implying that $\tau(G)\le \tau_k(G')$.
\end{proof}

\begin{theorem}\label{NP-complete DVC 2Pk+1 chordal}
\DVC[1] is \NP-complete on $\{P_5,2P_3\}$-free chordal graphs, and for all $k\ge 2$, \DVC[k] is \NP-complete on $2P_{k+1}$-free chordal graphs.
\end{theorem}

\begin{proof}
The problem is in \NP.
To prove \NP-hardness, we reduce from \textsc{Vertex Cover}.
Consider an input to the \textsc{Vertex Cover} problem consisting of a graph $G$ containing at least one edge and an integer~$\ell$.
Let $G'$ be the graph obtained from \cref{construction ladder} given $G$ and~$k$.
Following \cref{chordal vertex cover}, we infer that $G$ contains a vertex cover with size at most $\ell$ if and only if $G'$ contains a distance\=/$k$ vertex cover with size at most~$\ell$. 
The claimed \NP-hardness follows.
\end{proof}

\section{Polynomial-time algorithms}\label{sec:poly}

In this section, we identify, for each integer $k\ge 1$, an infinite family of graph classes in which \textsc{Distance\=/$k$ Dominating Set, Distance\=/$k$ Edge Dominating Set, Distance\=/$k$ Vertex Cover} and \textsc{Distance\=/$k$ Edge Cover} can be solved in polynomial time.

Let us first briefly summarize our approach.
We make use of the following structural property of $P_t$-free graphs.

\begin{theorem}[\Citeauthor{MR3492063}~\cite{MR3492063}]\label{characterization Pt-free graphs}
Let $t \geq 4$ be an integer, let $G$ be a connected $P_t$-free graph, and let $S$ be any minimum connected dominating set in~$G$.
Then the subgraph induced by $S$ in $G$ is either $P_{t-2}$-free or isomorphic to~$P_{t-2}$.
\end{theorem}

Using \cref{characterization Pt-free graphs}, we show that for every positive integer $k$, every connected $P_{2k+2}$\=/free graph has a {\dvds} with size at most two.
We then extend this result to show that for every two positive integers $k$ and $s$, every connected $(P_{2k+2}+sP_k)$\=/free graph has a {\dvds} with size bounded by a function of $k$ and $s$ only. 
The bound is given by the function $f_k(s)$ where
\begin{equation}\label{fks}
f_k(s) = \left\{%
\begin{array}{ll}2 &\text{ if }s=0,\\
  (s+1)k+2& \text{ if }s \geq 1.
  \end{array}\right.
\end{equation}

This already implies the existence of a polynomial-time algorithm for the {\DVDS} problem in any class of $(P_{2k+2}+sP_k)$\=/free graphs. 
A similar approach applies to the other three distance problems, using \cref{observation,lemma bounds}.

\medskip
\Cref{characterization Pt-free graphs} has the following consequence for distance\=/$k$ dominating sets in $P_{2k+2}$-free graphs.

\begin{lemma}\label{small distance-k dominating sets}
For every integer $k\ge 0$, every connected $P_{2k+2}$-free graph $G$ has a distance\=/$k$ dominating set that induces a path of order at most two.
\end{lemma}
\begin{proof}
The proof is by induction on~$k$. 
Suppose first that $k = 0$.
In this case, the statement says that every connected $P_{2}$-free graph $G$ has a distance-0 dominating set that induces a path of order at most two.
This follows directly since $G$ is edgeless and connected, hence, $G$ is a one-vertex graph.
Suppose now that $k\ge 1$ and consider a connected $P_{2k+2}$-free graph~$G$.
Let $S$ be a minimum connected dominating set in $G$ and let $G'$ be the subgraph of $G$ induced by $S$.
Following \cref{characterization Pt-free graphs}, we obtain that $G'$ is either $P_{2k}$-free or isomorphic to $P_{2k}$.
If $G'$ is $P_{2k}$-free, then the induction hypothesis implies that $G'$ has a distance\=/$(k-1)$ dominating set that induces a path of order at most two.
If $G'$ is isomorphic to $P_{2k}$, with vertices $v_1,\ldots, v_{2k}$ in order, then the vertex set $\{v_k,v_{k+1}\}$ is a distance\=/$(k-1)$ dominating set in $G'$.
In either case, $G'$ has a distance\=/$(k-1)$ dominating set $S'$ that induces a path of order at most two.
Since every vertex in $G$ is either in $S$ or has a neighbor in $S$, we infer that $S'$ is a distance\=/$k$ dominating set in $G$ that induces a path of order at most two.
\end{proof}

\Cref{small distance-k dominating sets} implies the following result about the existence of small {\dec}s.
    
\begin{corollary}\label{small distance-k edge cover}
For every integer $k\ge 0$, every nontrivial connected $P_{2k+2}$-free graph $G$ has a distance\=/$k$ edge cover of size one.
\end{corollary}

\begin{proof}
\Cref{small distance-k dominating sets} shows that $G$ has a distance\=/$k$ dominating set $D$ that induces a path of order at most $2$.
Using $D$, we define a {\dec} $F$ of size one., as follows.
If $|D|=1$, then we take $F=\{\{u,v\}\}$ where $u\in D$ and $v$ is any neighbor of $u$ in~$G$.
Note that such a vertex $v$ exists, since $G$ is connected and nontrivial.
If $|D|=2$, then we have $D = \{u,v\}$ for a pair $u,v$ of adjacent vertices in $G$, and we take $F=\{\{u,v\}\}$. In both cases, $F$ consists of a single edge of~$G$.
As $D$ is a distance\=/$k$ dominating set in $G$ we get that for every $w\in V(G)$ we have $\dist_G(w, F)\le \dist_G(w, D)\le k$, hence, $F$ is a {\dec} in $G$ of size one.
\end{proof}

\begin{sloppypar}
We next prove an upper bound of $f_k(s)$, where $f_k(s)$ is defined in \cref{fks}, on the distance-$k$ domination number of connected \hbox{$(P_{2k+2}+sP_k)$-free} graphs for all integers $s\ge 0$, using induction on $s$ and \cref{small distance-k dominating sets} as the base case.
\end{sloppypar}

\begin{lemma}\label{bound (P2k+2+sP_k)-free}
For every two integers $k\ge 1$ and $s\ge 0$, every connected $(P_{2k+2}+sP_k)$-free graph $G$ has a distance\=/$k$ dominating set of size at most $f_k(s)$ that induces a linear forest.
\end{lemma}

\begin{proof}
Fix an integer $k\ge 1$.
We use induction on $s$. 
For $s = 0$, the statement follows from \cref{small distance-k dominating sets}.

Suppose now that $s \ge 1$ and that every connected $(P_{2k+2}+(s-1)P_k)$-free graph has a distance\=/$k$ dominating set that induces a linear forest of order at most $f_k(s-1)$.
Let $G$ be a connected $(P_{2k+2}+sP_k)$-free graph.
If $G$ is $(P_{2k+2}+(s-1)P_k)$-free, then $G$ has a distance\=/$k$ dominating set that induces a linear forest of order at most $f_k(s-1) \leq f_k(s)$.
On the other hand, if $G$ is not  $(P_{2k+2}+(s-1)P_k)$-free, then there exists a set $S\subseteq V(G)$ inducing a $P_{2k+2}+(s-1)P_k$.
Note that $S$ induces a linear forest of order $(s+1)k+2 = f_k(s)$.
It thus suffices to show that $S$ is a distance\=/$k$ dominating set in~$G$.
Let $X= N(S)$ be the set of vertices not in $S$ and with a neighbor in $S$ and $Y = V(G) \setminus (S \cup X)$ be the set of vertices not in $S$ and without a neighbor in $S$.
Let $w$ be a vertex of~$G$. 
If $w$ belongs to $S\cup X$, then $\dist_G(w,S)\le 1\le k$.
So let $w\in Y$.
Since $G$ is connected, there exists a shortest path $P$ between $w$ and a vertex in $S$.
Since $G$ is $(P_{2k+2}+sP_k)$-free, the part of $P$ entirely contained in $Y$ has at most $k-1$ vertices.
Other than that, $P$ has exactly one vertex from $X$ and exactly one in $S$.
Thus, the length of $P$ is at most $k$, which implies $\dist_G(w,S)\le k$.
This shows that $S$ is a distance\=/$k$ dominating set in $G$ and completes the proof.
\end{proof}

\hyperref[dvds is also dvc]{\Cref*{observation}\ref*{dvds is also dvc}} and \cref{bound (P2k+2+sP_k)-free} imply the following.

\begin{corollary}\label{dvc bound (P2k+2+sP_k)-free}
For every two integers $k\ge 1$ and $s\ge 0$, every connected $(P_{2k+2}+sP_k)$-free graph $G$ has a distance\=/$k$ vertex cover of size at most $f_k(s)$ that induces a linear forest.
\end{corollary}

\Cref{lemma bounds,bound (P2k+2+sP_k)-free} also imply the following.

\begin{corollary}\label{des bound (P2k+2+sP_k)-free}
For every two integers $k\ge 1$ and $s\ge 0$, every connected $(P_{2k+2}+sP_k)$-free graph $G$ has a distance\=/$k$ edge dominating set of size at most $f_k(s)$.
Furthermore, if $G$ is nontrivial, then $G$ has a distance\=/$k$ edge cover of size at most $f_k(s)$.
\end{corollary}

Using \cref{bound (P2k+2+sP_k)-free,dvc bound (P2k+2+sP_k)-free,des bound (P2k+2+sP_k)-free}, we obtain the following algorithmic result.

\begin{theorem}\label{poly domination}
For every two integers $k\ge 1$ and $s\ge 0$, given a $(P_{2k+2}+sP_k)$-free graph $G$, a~minimum distance\=/$k$ dominating set, a minimum distance\=/$k$ vertex cover, and a minimum distance\=/$k$ edge dominating set in $G$ can be computed in polynomial time.
Furthermore, if $G$ has no isolated vertices, then a minimum distance\=/$k$ edge cover in $G$ can be computed in polynomial time.
\end{theorem}

\begin{proof}
Fix integers $k\ge 1$ and $s\ge 0$ and let $G$ be a $(P_{2k+2}+sP_k)$-free graph.
To compute a minimum distance\=/$k$ dominating set in $G$, a minimum {\deds}, a minimum {\dvc}, and (assuming $G$ has no isolated vertices) a minimum {\dec}, we first compute the connected components $G_1,\ldots, G_\ell$ of $G$, solve each of the four problems in each connected component $G_i$, and combine the obtained solutions.
We may assume that $G$ has at least one edge, since otherwise, the problems can be solved in time $\mathcal{O}(n)$.
Let us focus on one connected component $G_i$.
By \cref{bound (P2k+2+sP_k)-free,dvc bound (P2k+2+sP_k)-free,des bound (P2k+2+sP_k)-free}, the connected component $G_i$ has a {\dvds}, {\deds}, {\dvc}, and {\dec} with size at most $f_k(s)$.
Thus, to find a minimum {\dvds} or a minimum {\dvc} in $G_i$, it suffices to consider all subsets $S$ of vertices with size at most $f_k(s)$, check if $S$ forms a \dvds, resp.\ a \dvc, and return a smallest such set.
The same approach can be used, this time enumerating all edge sets of size at most $f_k(s)$, to find a minimum {\deds} or a minimum {\dec} in $G_i$.

It remains to analyze the running time. 
Let us write, as usual, $n = |V(G)|$, $m = |E(G)|$, and, $n_i = |V(G_i)|$ and $m_i = |E(G_i)|$ for all $i\in \{1,\ldots, \ell\}$.
Computing the connected components of $G$ can be done in time $\mathcal{O}(n+m)$.
Given a component $G_i$ and a set $S\subseteq V(G_i)$, testing if $S$ is a {\dvds}, resp.\ a {\dvc}, of $G_i$ can be done in time $\mathcal{O}(n_i+m_i)$, by using breadth-first search in $G_i$ up to distance $k$ from $S$ and verifying if all the vertices, resp.\ edges, have been reached.
We need to test $\mathcal{O}\big(n_i^{f_k(s)}\big)$ sets $S\subseteq V(G_i)$.
Hence, the overall time complexity on $G_i$ is $\mathcal{O}\big(n_i^{f_k(s)}\big(n_i+m_i)\big)$.
Since $n = \sum_{i = 1}^\ell n_i$, we have $\sum_{i = 1}^\ell n_i^{f_k(s)} \le \big(\sum_{i = 1}^\ell n_i\big)^{f_k(s)} = n^{f_k(s)}$.
Together with $n_i+m_i\le n+m$, this implies that a minimum {\dvds} or a minimum {\dvc} in $G$ can be computed in time $\mathcal{O}\big(n^{f_k(s)}(n+m)\big)$.
Similarly, a minimum {\deds} or a minimum {\dec} in $G$ can be computed in time $\mathcal{O}\big(m^{f_k(s)}(n+m)\big)$.
\end{proof}

\begin{remark}\label{DkVC poly on P2k+2-free graphs}
When $G$ is $P_{2k+2}$-free, the time complexity of the algorithm given by \cref{poly domination} to compute a minimum {\dvds} or a minimum {\dvc} in $G$ is independent of $k$, namely $\mathcal{O}(n^2(n+m))$, where $n = |V(G)|$ and $m = |E(G)|$, and similarly for the problems of computing a minimum {\deds} or a minimum {\dec}, in which case the complexity is $\mathcal{O}(m^2(n+m))$ (or $\mathcal{O}(n)$ if $m=0$).
Moreover, in all these cases, the time complexity can be further improved, as follows.
As shown by \cref{small distance-k dominating sets}, each connected $P_{2k+2}$-free graph has a distance\=/$k$ dominating set that induces a path of order at most two.
Following \hyperref[dvds is also dvc]{\cref*{observation}\ref*{dvds is also dvc}}, the same holds for a distance\=/$k$ vertex cover.
Similarly, by \cref{small distance-k edge cover}, every nontrivial connected $P_{2k+2}$-free graph has a distance\=/$k$ edge cover of size one., and, following \hyperref[dec is also deds]{\cref*{observation}\ref*{dec is also deds}}, the same holds for a distance\=/$k$ edge dominating set.
Therefore, it suffices to restrict the enumeration to cliques of size one. or two. 
Thus, the time complexity for this case can be improved to $\mathcal{O}((n+m)^2)$. 
A further improvement to $\mathcal{O}(n+m^2)$ can be obtained by first taking care of the trivial components.
\end{remark}

\begin{lemma}\label{bound (P4+sP2)-free vc}
For every integer $s\ge 0$, every connected $(P_4+sP_2)$-free graph $G$ has a distance-1 vertex cover of size at most $2s+2$, as well as a distance-1 edge dominating set of size at most $2s+2$.
\end{lemma}

\begin{proof}
We use induction on $s$. 
For $s = 0$, the statement follows from \cref{dvc bound (P2k+2+sP_k)-free,des bound (P2k+2+sP_k)-free}.

Suppose now that $s \ge 1$ and that every connected $P_{4}+(s-1)P_2$-free graph has a distance-$1$ vertex cover of size at most $2s$ and a distance-1 edge dominating set of size at most $2s$.
Let $G$ be a connected $(P_{4}+sP_2)$-free graph.
If $G$ is $P_{4}+(s-1)P_2$-free, then $G$ has a distance-$1$ vertex cover of size at most $2s$ and a distance-1 edge dominating set of size at most $2s$ and there is nothing to show.
On the other hand, if $G$ is not $P_{4}+(s-1)P_2$-free, then there exists a set $S\subseteq V(G)$ inducing a $P_{4}+(s-1)P_2$. 
Since $G$ is $(P_{4}+sP_2)$-free, every edge $e$ of $G$ either has an endpoint in $S$ or there is an edge connecting an endpoint of $e$ with a vertex of $S$.
In other words, every edge of $G$ is at distance at most $1$ from $S$.
Thus, $S$ is a distance-$1$ vertex cover in $G$ of size $2(s-1)+4 = 2s+2$.
For every $v\in S$ define $e_v$ to be an arbitrary edge such that $v$ is an endpoint of $e_v$.
Then $S'=\{e_v:v\in S\}$ is a distance-1 edge dominating set in $G$ of size at most $2s+2$.
\end{proof}

Using \cref{bound (P4+sP2)-free vc}, the same enumerative approach as for \cref{poly domination} can be implemented here and yields the following result.

\begin{theorem}\label{poly vertex cover}
For every integer $s\ge 0$, given a $(P_4+sP_2)$-free graph $G$, a minimum distance\=/$1$ vertex cover and a minimum distance\=/$1$ edge dominating set can be computed in polynomial time.
\end{theorem}

\section{Complexity dichotomies}\label{sec:dichotomies}

Let us now combine the results obtained in the previous two sections to get the complexity dichotomies for the four distance covering and domination problems in classes of $H$-free graphs.

\begin{theorem}\label{DVDS-DEC-dichotomy}
For every graph $H$ and every integer $k\ge 1$, \textsc{Distance\=/$k$ Dominating Set} and \textsc{Distance\=/$k$ Edge Cover} are solvable in polynomial time in the class of $H$-free graphs if $H$ is an induced subgraph of $P_{2k+2}+sP_k$ for some $s\ge 0$, and \NP-complete otherwise.
\end{theorem}

\begin{proof}
Fix a graph $H$ and let $\mathcal{G}$ be the class of $H$-free graphs.
Assume first that $H$ is not a linear forest.
Then $H$ either contains an induced cycle, or $H$ is a forest that contains an induced claw.
If $H$ contains an induced cycle, then for all $k\ge 1$, \textsc{Distance\=/$k$ Dominating Set} and \textsc{Distance\=/$k$ Edge Cover} are \NP-complete on $\mathcal{G}$ by \cref{NP-hardness cycle i=1,NP-hardness cycle i=2}.
On the other hand, if $H$ is a forest that contains an induced claw, then for all $k\ge 1$, \textsc{Distance\=/$k$ Dominating Set} and \textsc{Distance\=/$k$ Edge Cover} are \NP-complete on $\mathcal{G}$ by \cref{DVC and DVDS NP-complete claw-free,DEC and DEDS NP-complete claw-free}.

Assume now that $H$ is a linear forest.
Let $k\ge 1$. 
If $H$ contains $2P_{k+1}$ as an induced subgraph, then $\mathcal{G}$ contains the class of $2P_{k+1}$-free chordal graphs, and, hence, by \cref{DDS hardness on chordal graphs,DEC hardness on chordal graphs}, {\DDS} and {\DEC} are \NP-complete on $\mathcal{G}$.
It remains to analyze the case when $H$ is a $2P_{k+1}$-free linear forest.
Let $t$ denote the maximum order of a component of $H$ and let $C$ be a component of $H$ of order $t$.
If $t\le k$, then every component of $H$ has order at most $k$.
If $t\ge k+1$, then, since $H$ is $2P_{k+1}$-free, every component of $H$ other than $C$ has order at most $k$.
In either case, every component of $H$ other than $C$ has order at most $k$, and $H$ is an induced subgraph of $P_t+sP_k$ for some $s\ge 0$.
Since $H$ is $2P_{k+1}$-free, we have $t\le 2k+2$, and thus $H$ is in fact an induced subgraph of $P_{2k+2}+sP_k$ for some $s\ge 0$.
It follows that every $H$-free graph is $(P_{2k+2}+sP_k)$-free.
Thus, by \cref{poly domination} {\DDS} and {\DEC} can be solved in polynomial time for graphs in $\mathcal{G}$.
\end{proof}

\begin{theorem}\label{DVC-DEDS-dichotomy}
For every graph $H$, the following holds:
\begin{enumerate}
    \item \textsc{Distance\=/1 Vertex Cover} and \textsc{Distance\=/1 Edge Dominating Set} are solvable in polynomial time in the class of $H$-free graphs if $H$ is an induced subgraph of $P_4+sP_2$ for some $s\ge 0$, and \NP-complete otherwise.
    
    \item  For every integer $k\ge 2$, \textsc{Distance\=/$k$ Vertex Cover} and \textsc{Distance\=/$k$ Edge Dominating Set} are solvable in polynomial time in the class of $H$-free graphs if $H$ is an induced subgraph of $P_{2k+2}+sP_k$ for some $s\ge 0$, and \NP-complete otherwise.
\end{enumerate}
\end{theorem}

\begin{proof}
Fix a graph $H$ and let $\mathcal{G}$ be the class of $H$-free graphs.
If $H$ is not a linear forest, then for all $k\ge 1$, \cref{DVC and DVDS NP-complete claw-free,NP-hardness cycle i=1} imply that \textsc{Distance\=/$k$ Vertex Cover} is \NP-complete on $\mathcal{G}$, and, similarly, \cref{DEC and DEDS NP-complete claw-free,NP-hardness cycle i=2}  imply that \textsc{Distance\=/$k$ Edge Dominating Set} is \NP-complete on $\mathcal{G}$.
So let us examine the case when $H$ is a linear forest.

Consider first the case when $k = 1$. 
If $H$ contains $P_{5}$ or $2P_3$ as an induced subgraph, then $\mathcal{G}$ contains the class of $\{P_5,2P_3\}$-free chordal graphs, and, hence, by \cref{NP-complete DVC 2Pk+1 chordal,NP-complete DEDS 2Pk+1 chordal} both \textsc{Distance\=/$k$ Vertex Cover} and \textsc{Distance\=/$k$ Edge Dominating Set} are \NP-complete on $\mathcal{G}$.
Otherwise, we obtain that $H$ is $\{P_5,2P_3\}$-free.
Recall that $H$ is a linear forest.
Let us denote by $t$ the maximum order of a component of $H$ and let $C$ be a component of $H$ of order $t$.
If $t\le 2$, then every component of $H$ has order at most two.
If $t\ge 3$, then, since $H$ is $2P_3$-free, every component of $H$ other than $C$ has order at most two.
In either case, every component of $H$ other than $C$ has order at most two, which implies that $H$ is an induced subgraph of $P_{t}+sP_2$ for some $s\ge 0$.
Since $H$ is $P_5$-free, we have $t\le 4$, and, hence, every $H$-free graph is $(P_{4}+sP_2)$-free.
Thus, by \cref{poly vertex cover} both problems can be solved in polynomial time for graphs in~$\mathcal{G}$.

Suppose now that $k\ge 2$.
If $H$ contains $2P_{k+1}$ as an induced subgraph, then $\mathcal{G}$ contains the class of $2P_{k+1}$-free chordal graphs, and, hence, by \cref{NP-complete DVC 2Pk+1 chordal,NP-complete DEDS 2Pk+1 chordal} \textsc{Distance\=/$k$ Vertex Cover} and \textsc{Distance\=/$k$ Edge Dominating Set} are \NP-complete on $\mathcal{G}$.
Otherwise, $H$ is $2P_{k+1}$-free.
Again, let $t$ denote the maximum order of a component of $H$ and let $C$ be a component of $H$ of order~$t$.
If $t\le k$, then every component of $H$ has order at most $k$.
If $t\ge k+1$, then, since $H$ is $2P_{k+1}$-free, every component of $H$ other than $C$ has order at most $k$.
In either case, every component of $H$ other than $C$ has order at most $k$, and $H$ is an induced subgraph of $P_{t}+sP_k$ for some $s\ge 0$.
Since $H$ is $2P_{k+1}$-free, it is also $P_{2k+3}$-free, which implies that $t\le 2k+2$, and thus $H$ is an induced subgraph of $P_{2k+2}+sP_k$ for some $s\ge 0$.
It follows that every $H$-free graph is $(P_{2k+2}+sP_k)$-free.
Thus, by \cref{poly domination} both problems can be solved in polynomial time for graphs in $\mathcal{G}$.
\end{proof}

\Cref{DVDS-DEC-dichotomy,DVC-DEDS-dichotomy} readily imply \cref{full-dichotomy}.

\paragraph{Acknowledgements.}
This work is supported in part by the Slovenian Research and Innovation Agency (I0-0035, research program P1-0285 and research projects J1-60012, J1-70035, J1-70046, and N1-0370).
This work has also been supported by the European Commission's Horizon Europe Research and Innovation programme through the Marie Skłodowska-Curie Actions Staff Exchanges (MSCA-SE) under Grant Agreement no.~101182819 (COVER: (C)ombinatorial (O)ptimization for (V)ersatile Applications to (E)merging u(R)ban Problems).
This work has received funding from the Swiss State Secretariat for Education, Research and Innovation (SERI) under contract no.~24.00427 for the Swiss participation in COVER.

\paragraph{AI disclosure.}
The authors wrote the manuscript and used GPT-6 to review a draft. GPT-6 identified a counterexample for $k = 1$ to the original statement of \Cref{gammak1j reduction from edge dominating set} and suggested revised proofs of \Cref{gammak1j reduction from edge dominating set} and \Cref{DVC and DDS NP-complete line graphs}.
The authors verified both proofs and incorporated them into the final manuscript.

\printbibliography

\end{document}